\documentclass[reqno]{amsart}
\usepackage{amsmath}
\usepackage{amssymb}
\usepackage{amsthm}
\usepackage{mathtools}
\usepackage{letterswitharrows}
\usepackage{tikz-cd}
\usepackage{enumitem}
\setenumerate{label={\normalfont (\roman*)}}

\usepackage[utf8]{inputenc}
\usepackage[T1]{fontenc}
\usepackage{lmodern}
\usepackage[babel]{microtype}
\usepackage[english]{babel}
\usepackage{relsize}

\usepackage{seqsplit}
\usepackage{xstring}

\usepackage{graphicx}
\usepackage{subcaption}

\usepackage{geometry}
\usepackage{xcolor} 
\colorlet{darkishRed}{red!60!black}
\colorlet{darkishBlue}{blue!60!black}
\colorlet{darkishGreen}{green!60!black}
\colorlet{darkblue}{blue!70!black}
\colorlet{darkishViolet}{violet}
\usepackage[linktoc=all]{hyperref}
\hypersetup{
	colorlinks,
    linkcolor={darkishBlue},
	citecolor={darkishGreen},
	urlcolor={darkishBlue}
}
\usepackage[abbrev, msc-links]{amsrefs}
\usepackage[nameinlink, capitalise, noabbrev]{cleveref}
\crefformat{enumi}{#2#1#3}
\crefformat{equation}{#2(#1)#3}
\crefname{mainresult}{Theorem}{Theorems}
\usepackage{doi}

\renewcommand{\PrintDOI}[1]{\doi{#1}}

\let\setminus=\smallsetminus

\renewcommand{\leq}{\leqslant}
\renewcommand{\geq}{\geqslant}
\renewcommand{\ge}{\geq}
\renewcommand{\le}{\leq}

\newtheorem{theorem}{Theorem}[section]

\newtheorem{lemma}[theorem]{Lemma}

\newtheorem{setting}[theorem]{Setting}
\newtheorem{observation}[theorem]{Observation}

\newtheorem{problem}[theorem]{Problem}
\theoremstyle{definition}

\newtheorem{definition}[theorem]{Definition}
\newtheorem{construction}[theorem]{Construction}
\theoremstyle{remark}
\newtheorem{remark}[theorem]{Remark}

\newtheorem*{acknowledgment}{Acknowledgement}
\newtheorem*{aidisclosure}{AI disclosure}
\newtheorem*{claim*}{Claim}

\crefname{claim}{Claim}{Claims}
\AtEndEnvironment{proof}{\setcounter{claim}{0}}

\usepackage{etoolbox}

\crefname{setting}{Setting}{Settings}
\crefname{observation}{Observation}{Observations}
\crefname{construction}{Construction}{Constructions}
\Crefname{construction}{Construction}{Constructions}
  
\newcommand{\COMMENT}[1]{{}}

\let\eps=\varepsilon
\let\theta=\vartheta
\let\rho=\varrho
\let\phi=\varphi
\makeatletter

\def\calCommandfactory#1{%
  \expandafter\def\csname c#1\endcsname{\mathcal{#1}}}
\def\frakCommandfactory#1{%
  \expandafter\def\csname frak#1\endcsname{\mathfrak{#1}}}
   
\newcounter{ctr}
\loop
  \stepcounter{ctr}
  \edef\X{\@Alph\c@ctr}
  \expandafter\calCommandfactory\X
  \expandafter\frakCommandfactory\X
\ifnum\thectr<26
\repeat

\newcounter{mylabelcounter}

\makeatletter
\newcommand{\labelText}[2]{%
#1\refstepcounter{mylabelcounter}%
\immediate\write\@auxout{%
  \string\newlabel{#2}{{1}{\thepage}{{\unexpanded{#1}}}{mylabelcounter.\number\value{mylabelcounter}}{}}%
}%
}

\newcommand{\defn}[1]{{\color{darkishRed}{\emph{#1}}}}

\usepackage{needspace}
\usepackage{placeins}
\usetikzlibrary{arrows.meta,patterns}

\tikzset{
  kb vertex/.style={circle,draw=black,fill=white,inner sep=1.65pt,line width=.5pt},
  kb old/.style={draw=black!55,line width=.55pt},
  kb new/.style={draw=darkishBlue,line width=.95pt},
  kb optional/.style={draw=darkishRed,dashed,line width=.85pt},
  kb completion/.style={draw=darkishGreen,densely dashed,line width=1pt},
  kb boundary/.style={draw=black!60,line width=.45pt},
  kb arrow/.style={-{Stealth[length=2mm]},draw=black!65,line width=.6pt}
}

\newcommand{\ReplacementDiagram}{%
\begin{tikzpicture}[x=1cm,y=1cm,font=\small,absent/.style={draw=darkishRed,densely dashed,line width=.8pt}]
    \foreach \a in {0,7.4} {
        \begin{scope}[xshift=\a cm]
            \fill[black!6] (1.65,.2) rectangle (2.65,3.55);
            \draw[kb boundary,dashed] (1.65,.2)--(1.65,3.55);
            \draw[kb boundary,dashed] (2.65,.2)--(2.65,3.55);
            \node at (.35,4.35) {$U\setminus W$};
            \node at (3.95,4.35) {$W\setminus U$};
        \end{scope}
    }
    \node at (2.15,3.9) {$U\cap W$};
    \node[font=\footnotesize] at (9.55,3.9) {$(U\cap W)\setminus X$};
    \node at (2.15,4.95) {(a) In $G$};
    \node at (9.55,4.95) {(b) In $G'$};
    \foreach \i/\y in {1/.65,2/1.85,3/3.05} {
        \coordinate (u\i) at (.35,\y);
        \coordinate (x\i) at (2.15,\y);
        \coordinate (w\i) at (3.95,\y);
        \coordinate (v\i) at (7.75,\y);
        \coordinate (t\i) at (11.35,\y);
    }
    \foreach \i/\j/\c in {2/1/darkishGreen,3/2/darkishBlue} {
        \draw[draw=\c,line width=1.05pt] (u\i)--(x\j);
        \draw[draw=\c,line width=1.05pt] (x\i)--(w\j);
        \draw[draw=\c,line width=1.05pt] (v\i)--(t\j);
    }
    \draw[kb old] (u3)--(x1);
    \draw[absent] (x3)--(w1);
    \draw[absent] (v3)--(t1);
    \foreach \i in {1,2,3} {
        \draw[line width=.8pt] (u\i)--(x\i)--(w\i);
        \draw[line width=.8pt] (v\i)--(t\i);
        \node[kb vertex,label=left:$u_\i$] at (u\i) {};
        \node[kb vertex,draw=darkishRed,label={[font=\scriptsize]below:$x_\i$}] at (x\i) {};
        \node[kb vertex,label=right:$w_\i$] at (w\i) {};
        \node[kb vertex,label=left:$u_\i$] at (v\i) {};
        \node[kb vertex,label=right:$w_\i$] at (t\i) {};
    }
    \draw[kb arrow] (4.85,1.85)--(6.65,1.85);
    \node[font=\scriptsize,align=center] at (5.75,2.55) {delete $X$;\\add edges};
    \node[font=\small,text=darkishRed] at (2.15,-.3) {$x_3w_1\notin E(G)$};
    \node[font=\small,text=darkishRed] at (9.55,-.3) {$u_3w_1$ not added};
    \draw[draw=darkishGreen,line width=1.05pt] (0,-1.0)--(.65,-1.0);
    \node[anchor=west,font=\scriptsize] at (.8,-1.0) {for $u_2w_1$};
    \draw[draw=darkishBlue,line width=1.05pt] (5.4,-1.0)--(6.05,-1.0);
    \node[anchor=west,font=\scriptsize] at (6.2,-1.0) {for $u_3w_2$};
    \draw[absent] (9.1,-1.0)--(9.75,-1.0);
    \node[anchor=west,font=\scriptsize] at (9.9,-1.0) {non-edges};
\end{tikzpicture}%
}

\newcommand{\SideGraphPanel}[1]{%
    \fill[black!3] (0,2.9) rectangle (2.6,3.85);
    \draw[kb boundary] (0,2.9) rectangle (2.6,3.85);
    \node[font=\scriptsize] at (1.3,3.62) {$A\setminus B$};

    \fill[black!5] (0,.75) rectangle (2.6,2.65);
    \draw[kb boundary] (0,.75) rectangle (2.6,2.65);
    \fill[white] (1.3,2.03) ellipse (1.1 and .44);
    \draw[kb boundary] (1.3,2.03) ellipse (1.1 and .44);
    \node[font=\scriptsize,fill=white,inner sep=1pt] at (1.3,2.4) {$T$};
    \node[font=\scriptsize] at (1.3,.99) {$L_B\setminus L_A$};

    \ifnum#1=0
        \fill[darkishRed!7] (0,0) rectangle (2.6,.75);
        \fill[pattern=north east lines,pattern color=darkishRed!30] (0,0) rectangle (2.6,.75);
        \draw[kb boundary] (0,0) rectangle (2.6,.75);
        \node[font=\scriptsize,fill=white,inner sep=1pt] at (1.3,.15) {$L_A$};
    \fi

    \draw[kb old] (.32,3.15)--(.62,1.28);
    \draw[kb old] (2.28,3.15)--(1.98,1.93);
    \ifnum#1>1
        \draw[kb new] (.62,1.28)--(.62,1.93);
        \draw[kb new] (.62,1.28)--(1.98,1.28);
    \fi
    \ifnum#1>2
        \draw[kb completion] (.62,1.93)--(1.3,2.12)--(1.98,1.93);
    \fi

    \foreach \x/\y in {.32/3.15,2.28/3.15,.62/1.93,1.3/2.12,1.98/1.93,.62/1.28,1.98/1.28} {
        \node[kb vertex] at (\x,\y) {};
    }
    \ifnum#1=0
        \node[kb vertex] at (.62,.4) {};
        \node[kb vertex] at (1.98,.4) {};
    \fi
}

\newcommand{\SideGraphDiagram}{%
\begin{tikzpicture}[x=1cm,y=1cm,font=\small]
    \begin{scope}\SideGraphPanel{0}\end{scope}
    \begin{scope}[xshift=3.15cm]\SideGraphPanel{1}\end{scope}
    \begin{scope}[xshift=6.3cm]\SideGraphPanel{2}\end{scope}
    \begin{scope}[xshift=9.45cm]\SideGraphPanel{3}\end{scope}
    \node at (1.3,4.25) {$G[A]$};
    \node at (4.45,4.25) {$G[A\setminus L_A]$};
    \node at (7.6,4.25) {$G_A$};
    \node at (10.75,4.25) {$G_A^*$};
    \foreach \a in {2.7,5.85,9.0} {
        \draw[kb arrow] (\a,3.3)--(\a+.35,3.3);
    }
    \node[font=\scriptsize] at (4.45,.28) {delete $L_A$};
    \node[font=\scriptsize] at (7.6,.28) {add $F_A$};
    \node[font=\scriptsize] at (10.75,.28) {add selected pairs in $T$};

    \draw[kb old] (.1,-.55)--(.6,-.55);
    \node[anchor=west,font=\scriptsize] at (.72,-.55) {edges of $G$};
    \draw[kb new] (4.2,-.55)--(4.7,-.55);
    \node[anchor=west,font=\scriptsize] at (4.82,-.55) {edges in $F_A$};
    \draw[kb completion] (8.4,-.55)--(8.9,-.55);
    \node[anchor=west,font=\scriptsize] at (9.02,-.55) {edges added within $T$};
\end{tikzpicture}%
}

\newcommand{\SharpnessDiagram}{%
\begin{tikzpicture}[x=1cm,y=1cm,font=\small,
    sharp vertex/.style={circle,draw=black,fill=white,inner sep=1.7pt,line width=.5pt},
    sharp attachment/.style={draw=black!30,line width=.32pt},
    sharp optional/.style={draw=darkishRed!75,line width=.48pt},
    sharp clique/.style={draw=darkishGreen!80,line width=.48pt},
    sharp pair/.style={draw=darkishBlue,line width=1.1pt}]
    \coordinate (b) at (0,2.55);
    \coordinate (a) at (0,-2.55);
    \coordinate (xextra) at (2.8,3.7);
    \foreach \j in {1,...,4} {
        \coordinate (c\j) at ({1.45*cos(45+360*(\j-1)/4)},{1.45*sin(45+360*(\j-1)/4)});
    }
    \foreach \i/\pos in {1/3.4,2/5.6,r/8.8} {
        \coordinate (x\i) at (\pos,1.9);
        \coordinate (y\i) at (\pos,-1.9);
    }

    \fill[black!5,rounded corners=5pt] (-2.4,-3) rectangle (1.9,3);
    \node at (-.25,3.55) {$S$: clique on $6$ vertices};

    \foreach \i in {1,2,r} {
        \draw[sharp attachment] (b)--(x\i);
        \draw[sharp attachment] (a)--(y\i);
        \foreach \j in {1,...,4} {
            \draw[sharp attachment] (x\i)--(c\j);
            \draw[sharp attachment] (y\i)--(c\j);
        }
    }
    \draw[sharp optional] (b)--(xextra);
    \foreach \j in {1,...,4} {
        \draw[sharp optional] (xextra)--(c\j);
    }

    \foreach \j in {1,...,4} {
        \draw[sharp clique] (a)--(c\j);
        \draw[sharp clique] (b)--(c\j);
        \foreach \h in {1,...,4} {
            \ifnum\j<\h
                \draw[sharp clique] (c\j)--(c\h);
            \fi
        }
    }
    \draw[sharp clique,line width=.8pt] (b) to[out=180,in=180,looseness=1.2] (a);

    \foreach \i in {1,2,r} {
        \draw[sharp pair] (x\i)--(y\i);
        \node[sharp vertex,label=right:$x_\i$] at (x\i) {};
        \node[sharp vertex,label=right:$y_\i$] at (y\i) {};
    }
    \foreach \j in {1,...,4} {
        \node[sharp vertex] at (c\j) {};
    }
    \node at (7.2,1.9) {$\cdots$};
    \node[text=darkishBlue,font=\Large] at (7.2,0) {$\cdots$};
    \node at (7.2,-1.9) {$\cdots$};
    \node[sharp vertex,label=above:$b$] at (b) {};
    \node[sharp vertex,label=below:$a$] at (a) {};
    \node[sharp vertex,label=right:$x_{r+1}$] at (xextra) {};
    \node[anchor=west,font=\scriptsize] at (3,3.35) {optional};
\end{tikzpicture}%
}
\title{A sharp edge bound for graphs without $k$-blocks}
\author{Joseph Devine}
\begin{document}
\begin{abstract}
    A $k$-block is a maximal set of at least $k$ vertices in a graph, no two of which can be separated by deleting fewer than $k$ other vertices. We prove that every graph $G$ without a $k$-block, where $k\ge2$ and $|G|\ge k-1$, satisfies
    \[
    e(G)\le\left\lfloor\frac12\bigl((2k-3)|G|-(k-1)^2\bigr)\right\rfloor.
    \]
    The bound is sharp for every $k\ge3$ and every order at least $k-1$. For $k\ge3$, the optimal average-degree threshold forcing a $k$-block is therefore $2k-3$, which answers a question of Carmesin, Diestel, Hamann and Hundertmark.
\end{abstract}
\maketitle

\section{Introduction}\label{sec:introduction}

A graph may have low connectivity and still contain sets of vertices that are much harder to separate. Related notions include the highly connected vertex sets studied by Mader~\cite{Mader1978} and tangles~\cite{RobertsonSeymour1991}. A $k$-block is a maximal set of at least $k$ vertices, no two of which can be separated in the ambient graph by fewer than $k$ other vertices. Connecting paths may leave the set, so a $k$-block need not induce a $k$-connected subgraph. For example, for $k\ge3$, subdividing every edge of $K_{k+1}$ once produces a graph whose original vertices form an independent $k$-block, but which has no $k$-connected subgraph.

Mader~\cite{Mader1972} proved that average degree at least $4(k-1)$ forces a $k$-connected subgraph and therefore a $k$-block. For further work on average-degree conditions for $k$-connected subgraphs, see Carmesin~\cite{Carmesin2020}, Bernshteyn and Kostochka~\cite{BernshteynKostochka2016} and Krone~\cite{Krone2025}.

Carmesin, Diestel, Hamann and Hundertmark~\cite[Problem~3]{CDHH} asked for the smallest average degree that forces a $k$-block. They proved that $3(k-1)$ suffices and gave examples of $k$-block-free graphs whose average degrees approach $2k-3$ for $k\ge3$~\cite[Theorem~5.2 and Example~6]{CDHH}. We close this gap by proving the following bound on the number of edges.

\begin{theorem}\label{mainTheorem}
    Let $k\ge2$. Every $k$-block-free graph $G$ with $|G|\ge k-1$ satisfies
    \[
        e(G)\le\left\lfloor\frac12\bigl((2k-3)|G|-(k-1)^2\bigr)\right\rfloor.
    \]
\end{theorem}

In particular, every non-empty graph of average degree at least $2k-3$ contains a $k$-block. For $k\ge3$, this threshold is optimal, answering the question of Carmesin, Diestel, Hamann and Hundertmark. The construction in \cref{sec:sharpness} also shows that the edge bound is sharp for every $k\ge3$ and every order at least $k-1$.

The $1$-blocks are precisely the vertex sets of the connected components. The $2$-blocks are the vertex sets of the maximal $2$-connected subgraphs and the pairs of endvertices of bridges. For a connected graph with at least two vertices, the incidence graph of its $2$-blocks and cutvertices is the block-cutvertex tree~\cite[Section~3.1]{Diestel}. More generally, for each fixed $k$, a graph admits a tree-decomposition in which distinct $k$-blocks are contained in distinct bags~\cite[Theorem~1]{CDHS2014}. There are also duality and structure theorems for graphs without a $k$-block~\cite{DiestelEberenzErde2017,Weissauer2019} and applications of $k$-blocks to tree-width bounds for hereditary graph classes~\cite{LozinRazgon2022}.

\subsection{Proof strategy}

Suppose that the bound in \cref{mainTheorem} fails and choose a $k$-block-free graph $G$ with $|G|\ge k-1$ that violates it, with the fewest vertices among all such graphs. In \cref{sec:replacement}, we show that $G$ has a proper separation of order at most $k-2$. Choose such a separation $(A,B)$ of minimum order. In \cref{sec:sidegraphs}, we modify $G[A]$ and $G[B]$ to obtain $G_A$ and $G_B$, then add further edges to obtain $k$-block-free graphs $G_A^*$ and $G_B^*$, each with fewer vertices than $G$. In \cref{sec:counting}, we compare the sums of their edge and vertex counts with those of $G$. The excess inequality in \cref{completedSideGraphExcess} then shows that one of these smaller graphs must also violate \cref{mainTheorem}, contradicting the choice of $G$.

To prove that $G_A^*$ is $k$-block-free, suppose that it contains a $k$-block $K$. Since $G$ is $k$-block-free, some separation of $G$ of order below $k$ separates two vertices of $K$. By \cref{transferSeparations}, every such separation $(U,W)$ is $B$-dominant: $U\cap W$ has at least as many vertices in $B\setminus A$ as $A\cap B$ has in each of $U\setminus W$ and $W\setminus U$. By \cref{blockLocation}, we then have $K\setminus(A\cap B)\subseteq U\cap W$. We choose a proper separation $(C,D)$ of $G$ of order below $k$ that maximises the smaller of $|(A\cap B)\setminus C|$ and $|(A\cap B)\setminus D|$, as in \cref{blockFreeSetting}. By \cref{commonCut}, $K$ meets both $C\setminus D$ and $D\setminus C$. In the proof of \cref{completionFree}, we use \cref{restrictedSeparation} to construct a separation $(C',D')$ of $G_A$ of order below $k$ that also separates two vertices of $K$.

We choose the edges added to $G_A$ to form $G_A^*$ using clique completions and the half-graph patterns defined in \cref{halfGraphDefinition}. The graph $G_A^*$ may have edges between $C'\setminus D'$ and $D'\setminus C'$, so $(C',D')$ need not be a separation of $G_A^*$. In \cref{completionHalfGraph}, we construct orderings of these two sets in which every edge of $G_A^*$ between them has endvertex indices $i,j$ satisfying $i+j+|C'\cap D'|<k$. By \cref{halfGraph}, no $k$-block of $G_A^*$ meets both $C'\setminus D'$ and $D'\setminus C'$. This contradicts that $K$ meets both sets. Thus $G_A^*$ is $k$-block-free. The same argument with $A$ and $B$ interchanged applies to $G_B^*$.

\section{Terminology}

Graphs are finite and simple; graph-theoretic terms not defined within this paper are explained in~\cite{Diestel}.

For a finite sequence $\mathbf v=(v_1,\ldots,v_m)$, write $\overleftarrow{\mathbf v}:=(v_m,\ldots,v_1)$ for its reverse.

A \defn{separation} of a graph $G$ is an ordered pair $(A,B)$ of subsets of $V(G)$ such that $A\cup B=V(G)$ and no edge joins $A\setminus B$ to $B\setminus A$. Its \defn{order} is $|A\cap B|$ and it is \defn{proper} if both $A\setminus B$ and $B\setminus A$ are non-empty. It separates two vertices if one lies in $A\setminus B$ and the other in $B\setminus A$.

For a positive integer $k$, a set of vertices of a graph $G$ is \defn{$(<k)$-inseparable} if no separation of $G$ of order below $k$ separates two vertices of the set. A \defn{$k$-block} of $G$ is an inclusion-maximal $(<k)$-inseparable set of at least $k$ vertices. A graph is \defn{$k$-block-free} if it has no $k$-block.

For separations $(A,B)$ and $(C,D)$, the \defn{corner-diagram} has \defn{$AC$-corner} $(A\setminus B)\cap(C\setminus D)$, \defn{$A$-link} $(A\setminus B)\cap C\cap D$ and \defn{centre} $A\cap B\cap C\cap D$; define the other corners and links symmetrically.

\section{Extremal examples}\label{sec:sharpness}

\begin{figure}[htbp]
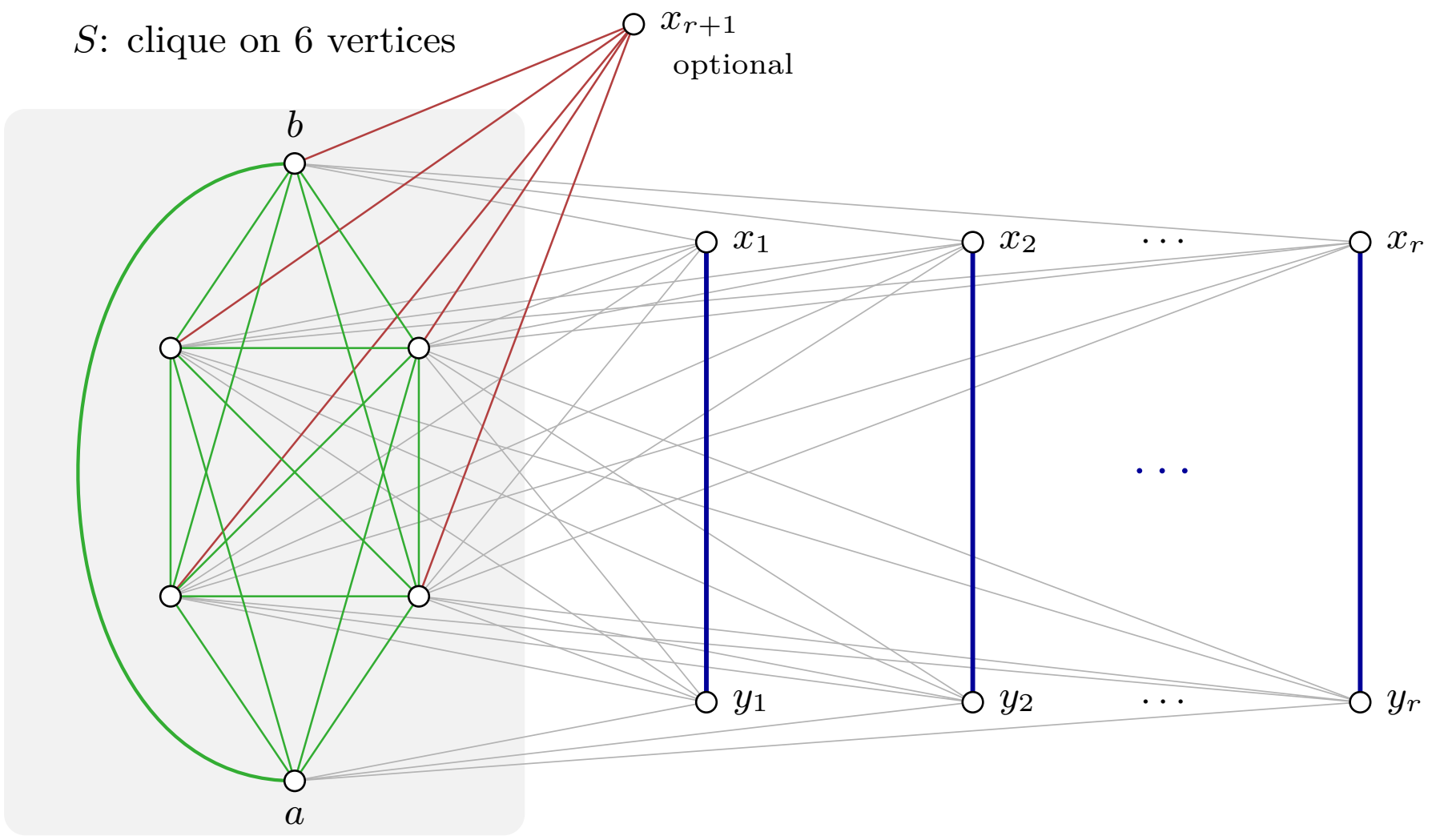

    \centering
    \SharpnessDiagram
    \caption{The sharpness construction for $k=7$.}
    \label{fig:sharpness}
\end{figure}

\begin{construction}\label{sharpnessConstruction}
    Let $k\ge3$ and $n\ge k-1$ be integers. To construct $G$, start with a clique $S$ of size $k-1$ and choose distinct vertices $a,b\in S$. Let $r:=\lfloor(n-k+1)/2\rfloor$. For each $1\le i\le r$, add vertices $x_i$ and $y_i$, then add an edge between them. If $n-k+1$ is odd, then also add a vertex $x_{r+1}$. Then add an edge between each $x_i$ and every vertex in $S$ except for $a$ and add an edge between each $y_i$ and every vertex in $S$ except for $b$. See \cref{fig:sharpness}.
\end{construction}

\begin{lemma}\label{sharpness}
    Let $k\ge3$ and $n\ge k-1$ be integers and let $G$ be obtained as in \cref{sharpnessConstruction}. Then $G$ is $k$-block-free, has order $n$ and satisfies $e(G)=\left\lfloor((2k-3)n-(k-1)^2)/2\right\rfloor$.
\end{lemma}

\begin{proof}
    Suppose that $G$ contains a $k$-block $K$. Since $|S|=k-1$, there is a vertex $v\in K\setminus S$. By the construction, $v$ has degree at most $k-1$, so $(\{v\}\cup N(v),V(G)\setminus\{v\})$ is a separation of order less than $k$. Thus $K\subseteq \{v\}\cup N(v)$. Since $|K|\ge k$, it follows that $K=\{v\}\cup N(v)$ and $d(v)=k-1$. Thus $v=x_i$ or $v=y_i$ for some $1\le i\le r$, since the additional vertex $x_{r+1}$, when present, has degree $k-2$. Without loss of generality, say $v=x_i$. Then $b,y_i\in N(v)\subseteq K$. Since $(\{y_i\}\cup N(y_i),V(G)\setminus\{y_i\})$ is a separation of order $k-1$ separating $b$ from $y_i$, this contradicts that $K$ is a $k$-block. Therefore $G$ is $k$-block-free.

    The graph has $n$ vertices. By counting the edges within $S$, those from the new vertices to $S$ and the edges joining the pairs, we obtain
    \[
        e(G)=\binom{k-1}{2}+(k-2)(n-k+1)+\left\lfloor\frac{n-k+1}{2}\right\rfloor=\left\lfloor\frac{(2k-3)n-(k-1)^2}{2}\right\rfloor.\qedhere
    \]
\end{proof}

\begin{definition}
    For a positive integer $k$, define the \defn{$k$-excess} of a graph $G$ by
    \[
        \eps_k(G):=e(G)-\left(k-\frac32\right)|G|+\frac12(k-1)^2.
    \]
\end{definition}

\begin{remark}
    The graph $G$ in \cref{sharpnessConstruction} has $\eps_k(G)=0$ if $n-k+1$ is even and $\eps_k(G)=-\frac12$ if $n-k+1$ is odd. With this notation, \cref{mainTheorem} states that $\eps_k(G)\le0$ for every integer $k\ge2$ and every $k$-block-free graph $G$ with $|G|\ge k-1$.
\end{remark}

\begin{observation}\label{cliqueExcess}
    For every positive integer $k$ and every non-negative integer $t$, we have $\eps_k(K_t)=\frac12(k-1-t)^2$.
\end{observation}

\begin{proof}
    By the definition of excess, $\eps_k(K_t)=\binom{t}{2}-(k-\frac32)t+\frac12(k-1)^2=\frac12(k-1-t)^2$.
\end{proof}

\section{Finding a small separation}\label{sec:replacement}

\subsection{Half-graph patterns}

\begin{definition}\label{halfGraphDefinition}
    Let $\mathbf p=(p_1,\ldots,p_m)$ and $\mathbf q=(q_1,\ldots,q_n)$ be orderings of two disjoint vertex sets. Let $\mathcal E\subseteq\{p_iq_j:1\le i\le m,\ 1\le j\le n\}$. For an integer $\ell$, the \defn{half-graph pattern with cutoff $\ell$ and eligible pairs $\mathcal E$} is $\mathcal H_\ell^{\mathcal E}(\mathbf p,\mathbf q):=\{p_iq_j\in\mathcal E:i+j\le\ell\}$. If $\mathcal E=\{p_iq_j:1\le i\le m,\ 1\le j\le n\}$, then we may omit the superscript $\mathcal E$.
\end{definition}

\begin{lemma}\label{halfGraph}
    Let $G$ be a graph and let $k$ be a positive integer. Let $U,W\subseteq V(G)$ satisfy $U\cup W=V(G)$ and $|U\cap W|<k$. Let $\mathbf u=(u_1,\ldots,u_{|U\setminus W|})$ and $\mathbf w=(w_1,\ldots,w_{|W\setminus U|})$ be orderings of $U\setminus W$ and $W\setminus U$, respectively. Let $\ell\le k-|U\cap W|$ be a non-negative integer and suppose that every edge of $G$ between $U\setminus W$ and $W\setminus U$ belongs to the half-graph pattern $\mathcal H_\ell(\mathbf u,\mathbf w)$.
    
    If $\ell+|U\cap W|<k$, then every $k$-block of $G$ is contained in $U$ or $W$. If $\ell+|U\cap W|=k$, then every $k$-block of $G$ that meets both $U\setminus W$ and $W\setminus U$ has exactly $k$ vertices and contains $U\cap W$.
\end{lemma}

\begin{proof}
    If $\ell=0$, then $(U,W)$ is a separation of $G$ of order below $k$, so every $k$-block of $G$ is contained in $U$ or $W$, as required. We may therefore assume that $\ell\ge1$. Suppose that a $k$-block $K$ of $G$ meets both $U\setminus W$ and $W\setminus U$.
    
    Let $i$ and $j$ be the largest indices such that $u_i\in K$ and $w_j\in K$, respectively. Suppose that $i+j>\ell$. Let $a\le i$ and $b\le j$ be positive integers such that $a+b=\ell+1$. Let $U':=U\cup\{w_q:q<b\}$ and $W':=W\cup\{u_p:p<a\}$. If $u_pw_q$ is an edge between $U'\setminus W'$ and $W'\setminus U'$, then $p\ge a$ and $q\ge b$, so $p+q\ge a+b=\ell+1$, which contradicts that $u_pw_q\in \mathcal H_\ell(\mathbf u,\mathbf w)$. Since $U'\cup W'=V(G)$, it then follows that $(U',W')$ is a separation of $G$. Its order is $|U\cap W|+a+b-2=|U\cap W|+\ell-1<k$, since $\ell\le k-|U\cap W|$. Since $u_i\in U'\setminus W'$ and $w_j\in W'\setminus U'$, this contradicts that both vertices belong to $K$. Therefore $i+j\le\ell$.
    
    By the maximality of $i$ and $j$, the block $K$ has at most $i$ vertices in $U\setminus W$ and at most $j$ vertices in $W\setminus U$. It follows that $K$ has at most $i+j$ vertices outside $U\cap W$, so $|K|\le|K\cap U\cap W|+i+j$. Since $i+j\le \ell\le k-|U\cap W|$, it follows that $|K|\le |K\cap U\cap W| + k-|U\cap W|\le k$. Since $K$ is a $k$-block, we have $|K|\ge k$, so $|K|=k$. Therefore $k\le|K\cap U\cap W|+k-|U\cap W|$, so $|K\cap U\cap W|=|U\cap W|$ and $U\cap W\subseteq K$. Since $|K|=k$ and $|K|\le|U\cap W|+\ell$, we have $|U\cap W|+\ell\ge k$. Since $\ell\le k-|U\cap W|$, it follows that $|U\cap W|+\ell=k$, as required.
\end{proof}

\subsection{The replacement argument}

\begin{lemma}\label{matchingExists}
    Let $G$ be a graph and let $(U,W)$ be a proper separation of minimum order. For every $X\subseteq U\cap W$, there is a matching of size $\min\{|X|,|U\setminus W|\}$ between $X$ and $U\setminus W$.
\end{lemma}

\begin{proof}
    Suppose that no such matching exists. By K\H{o}nig's theorem, there is a vertex cover $Z$ of the bipartite graph with sides $X$ and $U\setminus W$ and all edges of $G$ between them, where $|Z|<\min\{|X|,|U\setminus W|\}$. Then $((U\setminus X)\cup Z,W\cup Z)$ is a proper separation of $G$ of order $|U\cap W|-|X|+|Z|<|U\cap W|$, which contradicts the minimality of $|U\cap W|$.
\end{proof}

\begin{lemma}\label{replacementInseparable}
    Let $G$ be a graph and let $k$ be a positive integer. Let $(U,W)$ be a separation of $G$ and let $X$ be a non-empty subset of $U\cap W$ with an ordering $\mathbf x=(x_1,\ldots,x_{|X|})$.
    
    Suppose that there are sequences of distinct vertices $\mathbf u=(u_1,\ldots,u_{|X|})$ and $\mathbf w=(w_1,\ldots,w_{|X|})$ in $U\setminus W$ and $W\setminus U$, respectively, such that $x_i$ is adjacent to both $u_i$ and $w_i$ for each $i$. Let $G'$ be obtained from $G-X$ by adding any collection of pairs $u_iw_j$ such that $x_iw_j,x_ju_i\in E(G)$. If two vertices of $U\setminus X$ or of $W\setminus X$ are $(<k)$-inseparable in $G'$, then they are also $(<k)$-inseparable in $G$.
\end{lemma}

\begin{proof}
    Let $a$ and $b$ be distinct vertices in one of $U\setminus X$ or $W\setminus X$, say $U\setminus X$. Suppose that $a$ and $b$ are not $(<k)$-inseparable in $G$. Let $(C,D)$ be a separation of $G$ of order below $k$ where $a\in C\setminus D$ and $b\in D\setminus C$. Let $C':=(C\setminus X)\cup\{w_i:x_i\in X\cap C\cap D\}$ and $D':=(D\setminus X)\cup\{w_i:x_i\in X\cap C\cap D\}$.
    
    We have $C'\cup D'=V(G')$. Any edge of $G'$ between $C'\setminus D'$ and $D'\setminus C'$ has one end in $C\setminus D$ and the other in $D\setminus C$. Since $(C,D)$ is a separation of $G$, such an edge is not in $G$ and therefore has the form $u_iw_j$. By the definition of $G'$, we have $x_ju_i\in E(G)$. Since $x_j$ is adjacent to both $u_i$ and $w_j$, which are separated by $(C,D)$, it follows that $x_j\in C\cap D$. It follows that $w_j\in C'\cap D'$, which contradicts that $u_iw_j$ has endvertices in $C'\setminus D'$ and $D'\setminus C'$. Thus $(C',D')$ is a separation of $G'$.
    
    When constructing $(C',D')$ from $(C,D)$, we remove $|X\cap C\cap D|$ vertices from the original separator and add at most that many vertices, so $|C'\cap D'|\le|C\cap D|<k$. Since $a,b\in U\setminus X$ and every $w_i$ lies outside $U$, we have $a\in C'\setminus D'$ and $b\in D'\setminus C'$. Therefore $a$ and $b$ are not $(<k)$-inseparable in $G'$.
\end{proof}

\begin{figure}[!htbp]
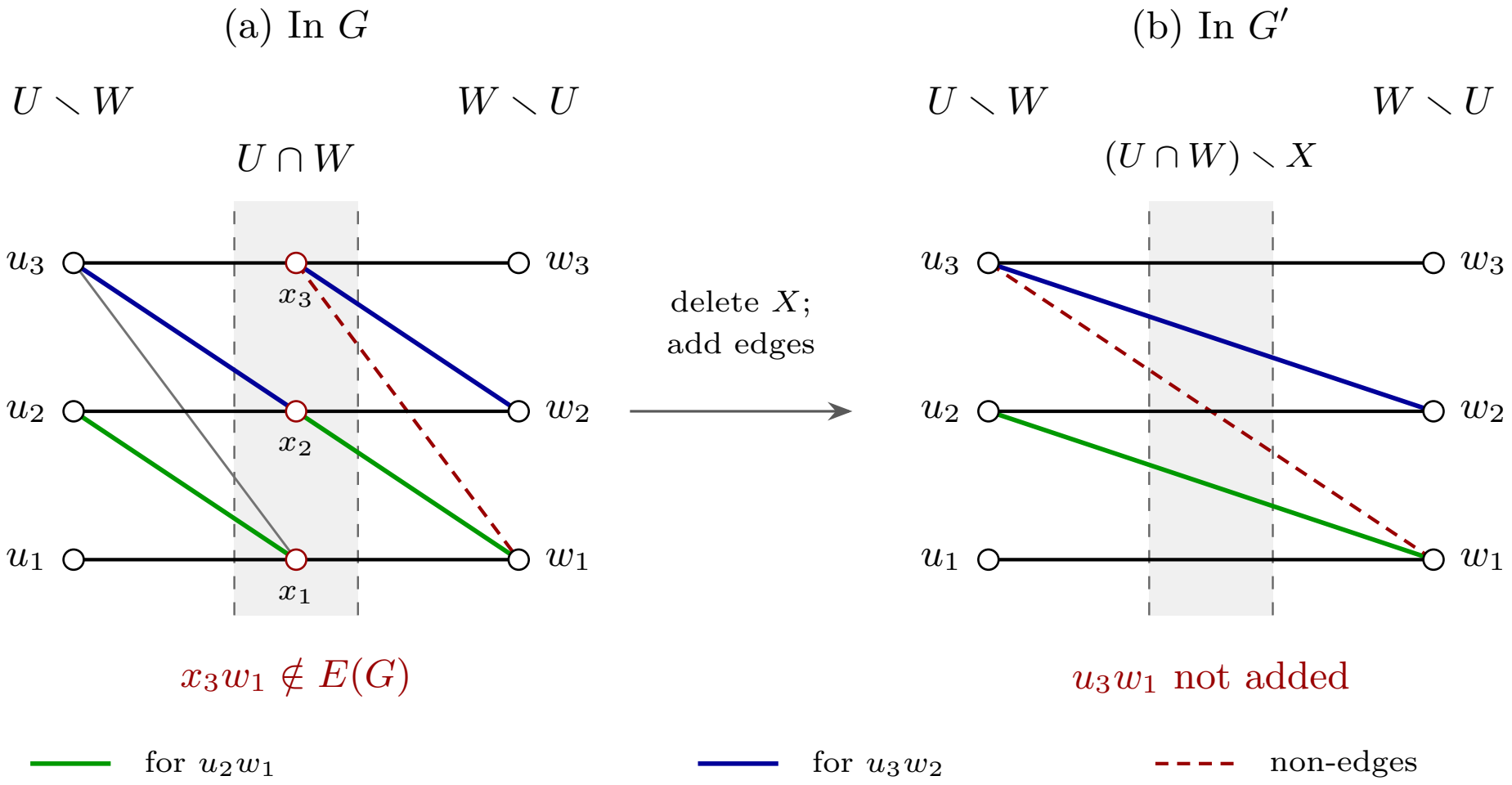

    \centering
    \ReplacementDiagram
    \caption{Here, $X=\{x_1,x_2,x_3\}$. Each added edge has the same colour as its two required adjacencies in $G$. The edges $u_iw_i$ are shown in black and are always added. Red dashed segments denote non-edges. The pair $u_3w_1$ is not added because $x_3w_1\notin E(G)$.}
    \label{fig:replacement}
\end{figure}

\begin{construction}\label{replacementSetting}
    Let $G$ be a graph and let $k$ be a positive integer. Let $(U,W)$ be a separation of $G$ of order below $k$. Let $X$ be a non-empty subset of $U\cap W$ with an ordering $\mathbf x=(x_1,\ldots,x_{|X|})$.
    
    Let $\mathbf u=(u_1,\ldots,u_{|X|})$ and $\mathbf w=(w_1,\ldots,w_{|X|})$ be sequences of distinct vertices in $U\setminus W$ and $W\setminus U$, respectively, such that $x_i$ is adjacent to both $u_i$ and $w_i$ for each $i$.  Let $\mathcal E:=\{u_iw_j:1\le i,j\le|X|,\ x_iw_j,x_ju_i\in E(G)\}$. Obtain $G'$ from $G-X$ by adding an edge between $u_i$ and $w_j$ for each pair $u_iw_j\in\mathcal E$ such that $j\le i$; see \cref{fig:replacement}.
\end{construction}

\begin{remark}\label{replacementHalfGraph}
    The pairs added in \cref{replacementSetting} form the half-graph pattern $\mathcal H_{|X|+1}^{\mathcal E}(\overleftarrow{\mathbf u},\mathbf w)$.
\end{remark}

\begin{lemma}\label{replacementBlocks}
    Let $G$ be a $k$-block-free graph. Let $(U,W)$ be a separation of $G$ of order below $k$ and let $X$ be a non-empty subset of $U\cap W$. Let $G'$ be obtained from $G$ as in \cref{replacementSetting}, using $(U,W)$ and $X$. Let $Z:=(U\cap W)\setminus X$. If $G'$ contains a $k$-block $K$, then $|U\cap W|=k-1$ and $Z\subseteq K$.
\end{lemma}

\begin{proof}
    Since $G$ is $k$-block-free, it follows from \cref{replacementInseparable} that $K$ meets both $U\setminus W$ and $W\setminus U$.

    Extend $\overleftarrow{\mathbf u}$ and $\mathbf w$ to orderings $\widehat{\mathbf u}$ of $U\setminus W$ and $\widehat{\mathbf w}$ of $W\setminus U$, respectively, by appending the remaining vertices arbitrarily. By \cref{replacementHalfGraph}, every edge of $G'$ between these sets belongs to $\mathcal H_{|X|+1}(\widehat{\mathbf u},\widehat{\mathbf w})$, since appending vertices does not change the positions of those already listed.

    Apply \cref{halfGraph} to $G'$ with vertex sets $U\setminus X$ and $W\setminus X$, with orderings $\widehat{\mathbf u}$ and $\widehat{\mathbf w}$ and with $\ell=|X|+1$. Their intersection is $Z$ and, since $|Z|+|X|=|U\cap W|<k$, we have $\ell\le k-|Z|$. Since $K$ meets both $U\setminus W$ and $W\setminus U$, it follows from \cref{halfGraph} that $\ell=k-|Z|$ and $Z\subseteq K$. Since $\ell=|X|+1$, it follows that $|U\cap W|=|Z|+|X|=|Z|+\ell-1=k-1$, as required.
\end{proof}

\begin{lemma}\label{replacementExcess}
    Let $G$ be a graph and let $k$ be a positive integer. Let $(U,W)$ be a separation of $G$ of order below $k$ and let $X$ be a non-empty subset of $U\cap W$. Let $G'$ be obtained from $G$ as in \cref{replacementSetting}, using $(U,W)$ and $X$. Then $\eps_k(G')\ge\eps_k(G)+(k-\frac12-|N(X)|)|X|$.
\end{lemma}

\begin{proof}
    For each $1\le j<i\le |X|$, let $P_{ij}:=\{x_ix_j,x_iw_j,x_ju_i\}$. For each $1\le i\le |X|$, let $P_{ii}:=\{x_iu_i,x_iw_i\}$. These sets of unordered vertex pairs are pairwise disjoint.

    For $j<i$, deleting the edges of $G$ in $P_{ij}$ and adding $u_iw_j$ when both $x_iw_j$ and $x_ju_i$ exist decreases the number of edges by at most two. For $P_{ii}$, both pairs are edges of $G$ and we replace these two edges by the new edge $u_iw_i$, so the number of edges decreases by exactly one.

    For every $1\le j\le i\le|X|$, the set $P_{ij}$ contains exactly two pairs between $X$ and $N(X)$. Every edge inside $X$ lies in one of these sets and every deleted edge outside them is between $X$ and $N(X)$. Since the sets $P_{ij}$ for $1\le j\le i\le|X|$ are pairwise disjoint and each of the $|X|$ sets $P_{ii}$ contributes a loss of one edge rather than two, we obtain $e(G)-e(G')\le|X||N(X)|-|X|$.

    Since $|G'|=|G|-|X|$, it follows that $\eps_k(G')-\eps_k(G)=(k-\frac32)|X|-(e(G)-e(G'))\ge(k-\frac12-|N(X)|)|X|$.
\end{proof}

\begin{observation}\label{minimumDegree}
    Let $k\ge2$. Let $G$ be a $k$-block-free graph with $|G|\ge k-1$ and $\eps_k(G)>0$, chosen with the fewest vertices among all such graphs. Then $G$ has minimum degree at least $k-1$.
\end{observation}

\begin{proof}
    Since every graph on $k-1$ vertices has non-positive excess, we have $|G|\ge k$. Suppose that some vertex $v$ has degree at most $k-2$. Then $G-v$ is $k$-block-free, has at least $k-1$ vertices and satisfies $\eps_k(G-v)=\eps_k(G)+k-\frac32-d_G(v)\ge\eps_k(G)+\frac12>0$. This contradicts the choice of $G$.
\end{proof}

\begin{lemma}\label{neighbourhoodLarge}
    Let $k\ge2$. Let $G$ be a $k$-block-free graph where $|G|\ge k-1$ and $\eps_k(G)>0$, chosen with the fewest vertices among all such graphs. Suppose that $G$ has a separation $(U,W)$ of order below $k$. Let $X\subseteq U\cap W$ be non-empty and suppose that there are matchings into each of $U\setminus W$ and $W\setminus U$ that saturate $X$. Then $|N(X)|\ge k$.
\end{lemma}

\begin{proof}
    Suppose that $|N(X)|\le k-1$. Label the matched vertices and construct $G'$ as in \cref{replacementSetting}.

    By \cref{minimumDegree}, $G$ has minimum degree at least $k-1$. Since $(U,W)$ is proper, we have $|U|,|W|\ge k$. Since the matching into $W\setminus U$ saturates $X$, we have $|W\setminus U|\ge |X|$. Since $U$ and $W\setminus U$ partition $V(G)$, we have $|G'|=|G|-|X|=|U|+|W\setminus U|-|X|\ge |U|\ge k$. Moreover, since $X$ is non-empty, $|G'|<|G|$. By \cref{replacementExcess} and the assumption $|N(X)|\le k-1$, we have $\eps_k(G')\ge\eps_k(G)+(k-\frac12-|N(X)|)|X|\ge\eps_k(G)+|X|/2>0$. By the choice of $G$, the graph $G'$ therefore contains a $k$-block $K$.

    Let $Z:=(U\cap W)\setminus X$. Applying \cref{replacementBlocks} to $G'$ and $K$, we have $|U\cap W|=k-1$ and $Z\subseteq K$. Since $Z$ is therefore $(<k)$-inseparable in $G'$, it follows by \cref{replacementInseparable} that $Z$ is $(<k)$-inseparable in $G$. Let $G_U$ be obtained from $G[U\setminus X]$ by adding an edge between every pair of non-adjacent vertices in $Z$. Define $G_W$ similarly. Since no separation of $G$ of order below $k$ separates two vertices of $Z$, every such separation restricts to a separation of order below $k$ of each $G_U$ and $G_W$. Since $G$ is $k$-block-free, every set of at least $k$ vertices in either graph has two vertices separated in $G$ by a separation of order below $k$, whose restriction still separates them. Thus $G_U$ and $G_W$ are $k$-block-free.

    Since $G_U$ contains $Z\cup\{u_1,\ldots,u_{|X|}\}$, it has at least $|Z|+|X|\ge k-1$ vertices. Therefore, since $G_U$ has fewer vertices than $G$, it follows by the choice of $G$ that $\eps_k(G_U)\le0$. Similarly, $\eps_k(G_W)\le0$.

    Since $|N(X)|\le k-1$, deleting $X$ from $G$ removes at most $(k-1)|X|+\binom{|X|}{2}$ edges. It follows that $\eps_k(G-X)\ge\eps_k(G)+(k-\frac32)|X|-(k-1)|X|-\binom{|X|}{2}=\eps_k(G)-|X|^2/2$. Every edge of $G-X$ belongs to at least one of $G_U$ and $G_W$. The graphs $G_U$ and $G_W$ share exactly the vertices in $Z$, which induces a clique in both graphs. Thus each pair of vertices in $Z$ is counted twice in $e(G_U)+e(G_W)$ and at most once in $e(G-X)$. Therefore, $e(G_U)+e(G_W)\ge e(G-X)+\binom{|Z|}{2}$ and $|G_U|+|G_W|=|G-X|+|Z|$.

    Using these edge and vertex counts in the definition of excess, we obtain $\eps_k(G_U)+\eps_k(G_W)\ge\eps_k(G-X)+\binom{|Z|}{2}-(k-\frac32)|Z|+\frac12(k-1)^2$. The last three terms can be rewritten as $\eps_k(K_{|Z|})$. Since $|Z|=k-1-|X|$, we have $\eps_k(K_{|Z|})=\frac12|X|^2$ by \cref{cliqueExcess}. Together with $\eps_k(G-X)\ge\eps_k(G)-\frac12|X|^2$, this yields $\eps_k(G_U)+\eps_k(G_W)\ge\eps_k(G)>0$. This contradicts that $\eps_k(G_U),\eps_k(G_W)\le0$.
\end{proof}

\subsection{A separation of order at most $k-2$}

\begin{lemma}\label{tShapedExists}
    Let $k\ge2$. Let $G$ be a $(k-1)$-connected, $k$-block-free graph. Then there are proper separations $(C,D)$ and $(U,W)$ of $G$ of order $k-1$ such that $C\setminus D\subseteq U\cap W$, $|C\cap U|\le k-1$ and $|C\cap W|\le k-1$.
\end{lemma}

\begin{proof}
    Since $G$ is $(k-1)$-connected, we have $|G|\ge k$. Since $G$ is $k$-block-free, the set $V(G)$ is not $(<k)$-inseparable, so $G$ has a proper separation of order below $k$. Since $G$ is $(k-1)$-connected, this separation has order $k-1$. Since $G$ is $k$-block-free, this separation cannot separate two $k$-blocks. The result then follows from \cite[Lemma~4.4]{CDHH}, applied with $k-1$ in place of $k$.
\end{proof}

\begin{lemma}\label{counterexampleNotConnected}
    Let $k\ge2$. Let $G$ be a $k$-block-free graph such that $|G|\ge k-1$ and $\eps_k(G)>0$, chosen with the fewest vertices among all such graphs. Then $G$ is not $(k-1)$-connected.
\end{lemma}

\begin{proof}
    Suppose that $G$ is $(k-1)$-connected. By \cref{tShapedExists}, there are proper separations $(C,D)$ and $(U,W)$ of $G$ of order $k-1$ such that $C\setminus D\subseteq U\cap W$, $|C\cap U|\le k-1$ and $|C\cap W|\le k-1$.

    Let $X:=C\setminus D$, which is non-empty since $(C,D)$ is proper. We have $|C|=|X|+|C\cap D|=|X|+k-1$. Since $U\cup W=V(G)$, we have $C\setminus W\subseteq U\setminus W$. Thus $|U\setminus W|\ge|C\setminus W|=|C|-|C\cap W|\ge|X|$. Similarly, $|W\setminus U|\ge|X|$.

    By \cref{matchingExists} applied to $(U,W)$ and $(W,U)$, there are matchings saturating $X$ into each of $U\setminus W$ and $W\setminus U$. By \cref{neighbourhoodLarge}, $|N(X)|\ge k$. Since $N(X)\subseteq C\cap D$, this is a contradiction since $|C\cap D|=k-1$.
\end{proof}

\section{Constructing block-free side graphs}\label{sec:sidegraphs}

\subsection{Dominant separations}

\begin{definition}
    Let $(A,B)$ and $(C,D)$ be separations of a graph $G$. We say that $(C,D)$ is \defn{$A$-dominant with respect to $(A,B)$} if, in their corner-diagram, the $A$-link is at least as large as both the $C$- and $D$-links. When it is clear from context, we omit the reference to $(A,B)$. We define $B$-dominant similarly.
\end{definition}

\begin{observation}\label{nonDominantCorner}
    Let $(A,B)$ be a proper separation of minimum order of a graph $G$. Let $(C,D)$ be a separation of $G$ that is not $A$-dominant. If the $D$-link is at least as large as the $C$-link, then the $AC$-corner is empty.
\end{observation}

\begin{proof}
    The corner-separation $(A\cap C,B\cup D)$ has smaller order than $(A,B)$, since the $A$-link is smaller than the $D$-link. The side $(B\cup D)\setminus(A\cap C)$ contains the non-empty set $B\setminus A$ so, by minimality of the order of $(A,B)$, the $AC$-corner is empty.
\end{proof}

\begin{lemma}\label{blockLocation}
    Let $k\ge2$. Let $(A,B)$ be a proper separation of a graph $G$ of order below $k$. Let $G'$ be a graph obtained from $G[A]$ by deleting vertices and adding edges between remaining vertices of $A\cap B$. Let $K$ be a $k$-block of $G'$. If a $B$-dominant separation $(U,W)$ of $G$ of order below $k$ separates two vertices of $K$, then every vertex of $K$ either lies in $A\cap B$ or the $A$-link.
\end{lemma}

\begin{proof}
    Since $(U,W)$ is $B$-dominant, both $A$-corner-separations $(A\cap U,B\cup W)$ and $(A\cap W,B\cup U)$ have order at most $|U\cap W|<k$. Since $A\cap B$ is contained in $B\cup W$ and $B\cup U$, the restrictions of these corner-separations to $V(G')$ are also separations of $G'$ of order below $k$. Since $K$ is a $k$-block, neither restriction separates two vertices of $K$. Since $(U,W)$ separates two vertices of $K$, it follows that $K$ does not have any vertices in either the $AU$-corner or the $AW$-corner. Thus $K\setminus(A\cap B)\subseteq U\cap W$, as required.
\end{proof}

\begin{lemma}\label{commonCut}
    Let $k\ge2$. Let $G$ be a $k$-block-free graph with a proper separation $(A,B)$ of order below $k$. Among all proper separations of $G$ of order below $k$, choose $(C,D)$ to maximise the smaller of the $C$- and $D$-link sizes in its corner-diagram with $(A,B)$.

    Let $G'$ be a graph obtained from $G[A]$ by deleting vertices and adding edges between remaining vertices of $A\cap B$. Suppose that $G'$ contains a $k$-block $K$. If every separation of $G$ of order below $k$ that separates two vertices of $K$ is $B$-dominant, then $C\setminus D$ and $D\setminus C$ each contain at least one vertex of $K$.
\end{lemma}

\begin{proof}
    Since $G$ is $k$-block-free, some proper separation $(U,W)$ of order below $k$ separates two vertices of $K$. By assumption, $(U,W)$ is $B$-dominant. By \cref{blockLocation}, every vertex of $K$ either lies in $A\cap B$ or the $A$-link. Thus the separator of $(A\cap U,B\cup W)$ together with the $W$-link contains $K\cup(A\cap B)$. Since $(U,W)$ is $B$-dominant, the corner-separation $(A\cap U,B\cup W)$ has order at most $|U\cap W|<k\le|K|$. The set $K\cup(A\cap B)$ has $|K|+|(A\cap B)\setminus K|$ vertices, so the $W$-link contains more than $|(A\cap B)\setminus K|$ vertices. Similarly, the $U$-link also contains more than $|(A\cap B)\setminus K|$ vertices.

    By the choice of $(C,D)$, both its $C$- and $D$-links therefore also have more than $|(A\cap B)\setminus K|$ vertices. Since both links are contained in $A\cap B$, it then follows that both links have at least one vertex in $K$, as required.
\end{proof}

\subsection{Construction and block-freeness}

\begin{setting}\label{sideGraphSetting}
    Let $k\ge2$. Let $G$ be a $k$-block-free graph that is not $(k-1)$-connected and let $(A,B)$ be a proper separation of minimum order.

    Let $\mathcal S_A$ be the set of all proper separations $(P,Q)$ of $G$ of order below $k$ that are not $A$-dominant and such that, in the corner-diagram with $(A,B)$, the $P$-link is at most the size of the $Q$-link. Define $\mathcal S_B$ similarly. Let $L_A$ and $L_B$ be the unions of the $P$-links over the separations in $\mathcal S_A$ and $\mathcal S_B$, respectively.

    If $L_B=\varnothing$, set $X_A=Y_A=\varnothing$. Otherwise, choose $(U_A,W_A)\in\mathcal S_B$ whose $U_A$-link is non-empty and let $X_A$ and $Y_A$ be subsets of the $U_A$- and $W_A$-links, respectively, such that $|X_A|=|Y_A|\le\min\{|B\setminus A|,k-|(A\cap U_A\cap W_A)\setminus L_A|-2\}$.

    Choose $X_B$ and $Y_B$ by the same procedure with $A$ and $B$ interchanged. Let $\mathbf x_A=(x_i)$, $\mathbf y_A=(y_j)$, $\mathbf x_B$ and $\mathbf y_B$ be orderings of $X_A$, $Y_A$, $X_B$ and $Y_B$, respectively.
\end{setting}

\begin{observation}\label{sideGraphRepresentatives}
    Assume \cref{sideGraphSetting}. There are sequences $\mathbf u_A=(u_i)$ and $\mathbf w_A=(w_j)$ in $B\setminus A$, each with distinct entries, such that $x_iu_i\in E(G)$ for each $i$ and $y_jw_j\in E(G)$ whenever $y_j\in L_B$.
\end{observation}

\begin{proof}
    By \cref{matchingExists}, we can choose separate matchings from $X_A$ and $Y_A\cap L_B$ into $B\setminus A$ that saturate $X_A$ and $Y_A\cap L_B$, respectively. For each $x_i\in X_A$, let $u_i$ be the vertex matched to $x_i$. For each $y_j\in Y_A\cap L_B$, let $w_j$ be the vertex matched to $y_j$. Since $|Y_A|\le|B\setminus A|$, choose distinct vertices $w_j\in B\setminus A$ for $y_j\in Y_A\setminus L_B$, avoiding the vertices matched to $Y_A\cap L_B$.
\end{proof}

\begin{construction}\label{sideGraphConstruction}
    Assume \cref{sideGraphSetting}. Choose sequences $\mathbf u_A=(u_i)$ and $\mathbf w_A=(w_j)$ as in \cref{sideGraphRepresentatives}.

    Let $\mathcal E_A$ consist of the pairs $x_i y_j$ such that $x_iw_j\in E(G)$ and, if $y_j\in L_B$, also $y_ju_i\in E(G)$. Let $F_A$ consist of the pairs in $\mathcal H_{|X_A|+1}^{\mathcal E_A}(\mathbf x_A,\mathbf y_A)$ whose endvertices lie outside $L_A$. Let $G_A:=G[A\setminus L_A]+F_A$.
\end{construction}

\begin{observation}\label{restrictedSeparation}
    Let $G$ be a graph and let $F_A$ and $G_A$ be obtained from $G$ as in \cref{sideGraphConstruction}. Let $(P,Q)$ be a separation of $G$. Suppose that $Z\subseteq V(G_A)$ satisfies $|Z|\le|(B\setminus A)\cap P\cap Q|$ and contains an endvertex of every edge of $F_A$ between $P\setminus Q$ and $Q\setminus P$.

    Let $P':=(P\cap V(G_A))\cup Z$ and $Q':=(Q\cap V(G_A))\cup Z$. Then $(P',Q')$ is a separation of $G_A$ of order at most $|P\cap Q|$.
\end{observation}

\begin{proof}
    By definition, $P'\cup Q'=V(G_A)$, $P'\setminus Q'\subseteq P\setminus Q$ and $Q'\setminus P'\subseteq Q\setminus P$. Since $(P,Q)$ is a separation of $G$, every edge of $G_A$ between $P\setminus Q$ and $Q\setminus P$ belongs to $F_A$ and therefore has an endvertex in $Z\subseteq P'\cap Q'$. Thus there is no edge between $P'\setminus Q'$ and $Q'\setminus P'$, so $(P',Q')$ is a separation of $G_A$.

    We have $P'\cap Q'=(P\cap Q\cap V(G_A))\cup Z$, so $|P'\cap Q'|\le|P\cap Q\cap V(G_A)|+|Z|$. Since $V(G_A)\subseteq A$, the sets $P\cap Q\cap V(G_A)$ and $(B\setminus A)\cap P\cap Q$ are disjoint subsets of $P\cap Q$. Since $|Z|\le|(B\setminus A)\cap P\cap Q|$, it follows that $|P'\cap Q'|\le|P\cap Q|$.
\end{proof}

\begin{construction}\label{blockFreeSetting}
    Assume \cref{sideGraphSetting}. Apply \cref{sideGraphConstruction} to $(A,B)$ and $(B,A)$ to obtain $F_A,G_A$ and $F_B,G_B$, respectively. Let $T:=(A\cap B)\setminus(L_A\cup L_B)$.

    Among all proper separations of $G$ of order below $k$, choose $(C,D)$ to maximise the smaller of the $C$- and $D$-link sizes in its corner-diagram with $(A,B)$. Let $R_A:=V(G_A)\cap((C\cap D)\cup L_B)$. Choose orderings $\mathbf p_A$ and $\mathbf q_A$ of $T\setminus D$ and $T\setminus C$, respectively, placing the vertices belonging to $Y_A$ before the other vertices in each ordering. Let $G_A^*$ be obtained from $G_A$ by completing $T\cap C$ and $T\cap D$ to cliques and adding $\mathcal H_{k-|R_A|-1}(\mathbf p_A,\mathbf q_A)$. Define $R_B$, $\mathbf p_B$, $\mathbf q_B$ and $G_B^*$ analogously with $A$ and $B$ interchanged, using the same separation $(C,D)$.
\end{construction}

\begin{remark}
    In one case of \cref{completionFree}, we delete $Y_A\cap(T\setminus D)$ from $\mathbf p_A$ and $Y_A\cap(T\setminus C)$ from $\mathbf q_A$, then re-index from $1$. Placing $Y_A$ first in both orderings makes each new index equal to its original value minus the number deleted from that ordering. This is used in \cref{completionHalfGraph} to obtain $i+j+|C'\cap D'|<k$, so we can apply \cref{halfGraph}.
\end{remark}

\begin{figure}[!htbp]
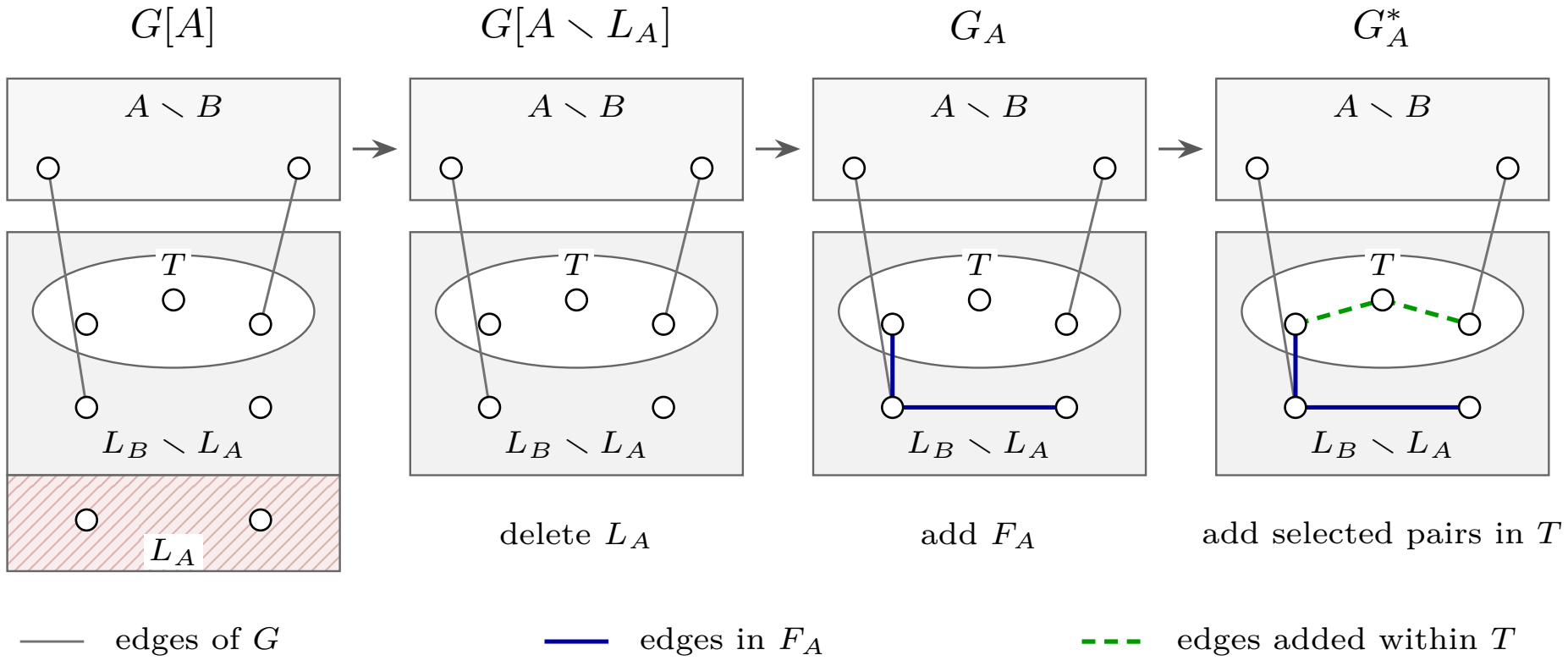

\centering
\SideGraphDiagram
\caption{Delete $L_A$, add $F_A$, then add selected edges within $T$. The separator is partitioned into $L_A$, $L_B\setminus L_A$ and $T$. No edge of $F_A$ lies within $T$, since $X_A\subseteq L_B$.}
\label{fig:sidegraphs}
\end{figure}

\begin{setting}\label{completedSideGraphSetting}
    Assume \cref{sideGraphSetting}. Apply \cref{sideGraphConstruction} to $(A,B)$ and $(B,A)$ to obtain $\mathbf u_A=(u_i)$, $\mathbf w_A=(w_j)$, $\mathcal E_A$, $F_A$, $G_A$ and $\mathbf u_B$, $\mathbf w_B$, $\mathcal E_B$, $F_B$, $G_B$, respectively.

    Using these choices, apply \cref{blockFreeSetting} to obtain $T$, the separation $(C,D)$, the sets $R_A,R_B$, the orderings $\mathbf p_A,\mathbf q_A,\mathbf p_B,\mathbf q_B$ and the graphs $G_A^*,G_B^*$.
\end{setting}

\begin{observation}\label{nonDominantCrossing}
    Assume \cref{completedSideGraphSetting}. Let $(P,Q)\in\mathcal S_B$. Every edge of $G_A^*$ between $P\setminus Q$ and $Q\setminus P$ is $x_iy_j\in F_A$ for some $i$ and $j$, such that $u_i$ and $w_j$ lie in the $B$-link in the corner-diagram of $(A,B)$ and $(P,Q)$.
\end{observation}

\begin{proof}
    The $P$-link $(A\cap B)\setminus Q$ is contained in $L_B$. Since $T\subseteq(A\cap B)\setminus L_B$, we have $T\subseteq Q$. Let $e$ be an edge of $G_A^*$ between $P\setminus Q$ and $Q\setminus P$. Since $(P,Q)$ is a separation of $G$, we have $e\notin E(G)$. Every edge in $E(G_A^*)\setminus E(G_A)$ has both endvertices in $T\subseteq Q$, so $e\in E(G_A)$. Thus $e\in F_A$. Let $i$ and $j$ be the indices such that $e=x_iy_j$.

    Let $v$ be the endvertex of $e$ that lies in $P\setminus Q$. Since $v\in A\cap B$, it lies in the $P$-link and therefore in $L_B$. If $v=x_i$, then $vu_i\in E(G)$ and, since $x_iy_j\in\mathcal E_A$, it follows that $vw_j\in E(G)$. If $v=y_j$, then $y_j\in L_B$, so $vw_j\in E(G)$ and, since $x_iy_j\in\mathcal E_A$, we also have $vu_i\in E(G)$. Thus $v$ is adjacent to both $u_i$ and $w_j$ in $G$. Since $v\in P\setminus Q$ and $(P,Q)$ is a separation of $G$, both $u_i$ and $w_j$ lie in $P$. By \cref{nonDominantCorner}, the $BP$-corner is empty. Since $u_i,w_j\in B\setminus A$, they both therefore lie in the $B$-link.
\end{proof}

\begin{lemma}\label{blockAvoidsOneSet}
    Assume \cref{completedSideGraphSetting}. For every $k$-block $K$ of $G_A^*$, at least one of $X_A\setminus L_A$ and $Y_A\setminus L_A$ is disjoint from $K$.
\end{lemma}

\begin{proof}
    If $L_B=\varnothing$, then $X_A=Y_A=\varnothing$, so we are done. We may now assume that $L_B$ is non-empty. Obtain $\widehat{\mathbf x}_A$ from $\mathbf x_A$ by deleting the vertices in $L_A$ and then appending all vertices of $(U_A\setminus W_A)\cap(A\setminus L_A)$ outside $X_A$ in arbitrary order. Obtain $\widehat{\mathbf y}_A$ analogously from $\mathbf y_A$.

    By \cref{nonDominantCrossing}, every edge of $G_A^*$ between $U_A\setminus W_A$ and $W_A\setminus U_A$ is some $x_iy_j\in F_A$. Its endvertices have positions at most $i$ and $j$ in $\widehat{\mathbf x}_A$ and $\widehat{\mathbf y}_A$, respectively. Since $x_iy_j\in F_A$, we have $i+j\le|X_A|+1$, so every such edge belongs to $\mathcal H_{|X_A|+1}(\widehat{\mathbf x}_A,\widehat{\mathbf y}_A)$.

    The vertex sets $U_A\cap(A\setminus L_A)$ and $W_A\cap(A\setminus L_A)$ have intersection $(A\cap U_A\cap W_A)\setminus L_A$. By the choice of $X_A$ in \cref{sideGraphSetting}, we have $|X_A|+1+|(A\cap U_A\cap W_A)\setminus L_A|<k$. By \cref{halfGraph} applied to $G_A^*$ with these vertex sets, the orderings $\widehat{\mathbf x}_A,\widehat{\mathbf y}_A$ and $\ell=|X_A|+1$, it follows that $K\subseteq U_A$ or $K\subseteq W_A$.

    If $K\subseteq U_A$, then $Y_A\setminus L_A$ is disjoint from $K$; otherwise, $X_A\setminus L_A$ is disjoint from $K$.
\end{proof}

\begin{lemma}\label{transferSeparations}
    Assume \cref{completedSideGraphSetting}. Every separation of $G$ of order below $k$ that separates two vertices of a $k$-block of $G_A^*$ is $B$-dominant.
\end{lemma}

\begin{proof}
    Let $K$ be a $k$-block of $G_A^*$. By \cref{blockAvoidsOneSet}, at least one of the sets $X_A\setminus L_A$ and $Y_A\setminus L_A$ is disjoint from $K$. Let $Z$ be such a set. Every edge of $F_A$ has one endvertex in $X_A\setminus L_A$ and the other in $Y_A\setminus L_A$, so $Z$ contains an endvertex of every edge of $F_A$. Suppose that a proper non-$B$-dominant separation $(P,Q)$ of $G$ of order below $k$ separates two vertices of $K$ in $G$. Without loss of generality, in the corner-diagram with $(A,B)$, suppose that the size of the $P$-link is at most that of the $Q$-link. Then $(P,Q)\in\mathcal S_B$.

    By \cref{nonDominantCrossing}, every edge of $G_A^*$ crossing $(P,Q)$ is some $x_iy_j\in F_A$ such that $u_i,w_j$ lie in the $B$-link. Let $Z'$ be the set of vertices of $Z$ incident with an edge in $G_A^*$ between $P\setminus Q$ and $Q\setminus P$. Then $Z'$ contains an endvertex of every edge of $F_A$ crossing $(P,Q)$. If $Z\subseteq X_A\setminus L_A$, the vertices $u_i$ with $x_i\in Z'$ are distinct and, by \cref{nonDominantCrossing}, lie in the $B$-link. Otherwise, the vertices $w_j$ with $y_j\in Z'$ are distinct and, by \cref{nonDominantCrossing}, lie in the $B$-link. Thus $|Z'|\le |(B\setminus A)\cap P\cap Q|$.

    Let $P':=(P\cap(A\setminus L_A))\cup Z'$ and $Q':=(Q\cap(A\setminus L_A))\cup Z'$. Since $Z'$ and $K$ are disjoint, it follows by \cref{restrictedSeparation} applied to $(P,Q)$ and $Z'$ that $(P',Q')$ is a separation of $G_A$ of order at most $|P\cap Q|$ which separates two vertices of $K$. Since $|P\cap Q|<k$, it follows that $(P',Q')$ has order less than $k$. Since the $P$-link is contained in $L_B$, it follows that $T\subseteq Q$ and so $T\subseteq Q'$. Thus $(P',Q')$ is also a separation of $G_A^*$ of order less than $k$ which separates two vertices in $K$. This contradicts that $K$ is a $k$-block in $G_A^*$.
\end{proof}

\begin{lemma}\label{completionHalfGraph}
    Assume \cref{completedSideGraphSetting}. Let $Z\subseteq(A\cap B)\setminus L_A$ such that $Z\cap(T\setminus D)$ and $Z\cap(T\setminus C)$ are initial segments of $\mathbf p_A$ and $\mathbf q_A$, respectively. Let $C':=((A\cap C)\setminus L_A)\cup Z$ and $D':=((A\cap D)\setminus L_A)\cup Z$. If $(C',D')$ is a separation of $G_A$ of order below $k$, then every $k$-block of $G_A^*$ is contained in $C'$ or $D'$.
\end{lemma}

\begin{proof}
    Let $z_C:=|Z\cap(T\setminus D)|$ and $z_D:=|Z\cap(T\setminus C)|$. Every vertex of $(C'\cap D')\setminus R_A$ lies in $Z\setminus L_B\subseteq T$ and outside $C\cap D$, so it belongs to $Z\cap(T\setminus D)$ or $Z\cap(T\setminus C)$. Therefore $|C'\cap D'|\le|R_A|+z_C+z_D$.

    Obtain orderings $\widehat{\mathbf p}_A$ of $C'\setminus D'$ and $\widehat{\mathbf q}_A$ of $D'\setminus C'$ by deleting the vertices of $Z$ from $\mathbf p_A$ and $\mathbf q_A$, respectively, and then appending the vertices of $(C'\setminus D')\setminus T$ and $(D'\setminus C')\setminus T$, respectively, in arbitrary order.

    Consider an edge of $G_A^*$ between $C'\setminus D'$ and $D'\setminus C'$. Since $(C',D')$ is a separation of $G_A$, this edge lies in $E(G_A^*)\setminus E(G_A)$ and has both endvertices in $T$. Its endvertices lie in $C\setminus D$ and $D\setminus C$, respectively, so the edge joins $T\setminus D$ to $T\setminus C$ and therefore belongs to $\mathcal H_{k-|R_A|-1}(\mathbf p_A,\mathbf q_A)$. Let $i$ and $j$ be its endvertex positions in $\widehat{\mathbf p}_A$ and $\widehat{\mathbf q}_A$, respectively. Since the deleted vertices form initial segments, its endvertices have positions $i+z_C$ and $j+z_D$ in $\mathbf p_A$ and $\mathbf q_A$, respectively. Thus $i+j+|C'\cap D'|\le i+j+|R_A|+z_C+z_D<k$.

    Let $\ell:=k-|C'\cap D'|-1$. Since $|C'\cap D'|<k$, it follows that $\ell\ge0$. Every edge between $C'\setminus D'$ and $D'\setminus C'$ therefore belongs to $\mathcal H_\ell(\widehat{\mathbf p}_A,\widehat{\mathbf q}_A)$. Since $\ell+|C'\cap D'|<k$, the result follows from \cref{halfGraph}.
\end{proof}

\begin{lemma}\label{completionFree}
    Assume \cref{completedSideGraphSetting}. Then $G_A^*$ and $G_B^*$ are $k$-block-free.
\end{lemma}

\begin{proof}
    Suppose that $G_A^*$ contains a $k$-block $K$. By \cref{transferSeparations}, every separation of $G$ of order below $k$ that separates two vertices of $K$ is $B$-dominant. By \cref{commonCut}, $(C,D)$ separates two vertices of $K$ in $G$. Since $(C,D)$ has order below $k$, it follows from \cref{transferSeparations} applied to $(C,D)$ that $(C,D)$ is $B$-dominant.

    If $F_A=\varnothing$, set $Z:=\varnothing$. Otherwise, let $Z$ be one of $X_A\setminus L_A$ and $Y_A\setminus L_A$ that is disjoint from $K$; such a set exists by \cref{blockAvoidsOneSet}. Every edge of $F_A$ has one endvertex in $X_A\setminus L_A$ and the other in $Y_A\setminus L_A$, so $Z$ contains an endvertex of every edge of $F_A$.

    Suppose that $F_A\ne\varnothing$. Since $Z$ is contained in either $X_A$ or $Y_A$, and $|X_A|=|Y_A|$, we have $|Z|\le|X_A|$. Since $X_A$ is contained in the $U_A$-link, this link has size at least $|Z|$. The separation $(U_A,W_A)$ is proper and has order below $k$, so the choice of $(C,D)$ ensures that the smaller of the $C$- and $D$-links is at least as large as the smaller of the $U_A$- and $W_A$-links. As the $U_A$-link is no larger than the $W_A$-link, both the $C$- and $D$-links have size at least $|Z|$. Since $(C,D)$ is $B$-dominant, its $B$-link also has size at least $|Z|$. If $F_A=\varnothing$, then $Z=\varnothing$. Thus, in either case, $|Z|$ is at most the size of the $B$-link.

    Let $C':=((A\cap C)\setminus L_A)\cup Z$ and $D':=((A\cap D)\setminus L_A)\cup Z$. Since $Z$ and $K$ are disjoint, it follows by \cref{restrictedSeparation} applied to $(C,D)$ and $Z$ that $(C',D')$ is a separation of $G_A$ of order at most $|C\cap D|<k$ which separates two vertices of $K$.

    Since $X_A\subseteq L_B$, it follows from the choice of $Z$ that $Z\cap T$ is either empty or equal to $Y_A\cap T$. In each of $\mathbf p_A$ and $\mathbf q_A$, the vertices belonging to $Y_A$ come first, so those vertices in $Z$ form an initial segment of each ordering. By \cref{completionHalfGraph}, $K\subseteq C'$ or $K\subseteq D'$, which contradicts that $(C',D')$ separates two vertices of $K$. Therefore $G_A^*$ is $k$-block-free. Similarly, $G_B^*$ is $k$-block-free.
\end{proof}

\section{Counting the edges}\label{sec:counting}

\subsection{Choosing the parameters}

\begin{lemma}\label{largeLink}
    Let $k\ge2$. Let $G$ be a $k$-block-free graph with $|G|\ge k-1$ and $\eps_k(G)>0$, chosen with the fewest vertices among all such graphs. Let $(A,B)$ be a proper separation of minimum order and let $(C,D)$ be a proper separation of order below $k$. Then $(C,D)$ is $A$-dominant or $B$-dominant.
\end{lemma}

\begin{proof}
    Suppose that $(C,D)$ is neither $A$-dominant nor $B$-dominant. Without loss of generality, suppose that the $D$-link is at least as large as the $C$-link. Then the $A$- and $B$-links are both smaller than the $D$-link. Since $(A,B)$ has minimum order, we have $|A\cap B|\le|C\cap D|$. The centre lies in both separators, so the total size of the $A$- and $B$-links is at least the total size of the $C$- and $D$-links. It follows that the $A$- and $B$-links are both larger than the $C$-link.

    By \cref{nonDominantCorner}, the $AC$- and $BC$-corners are empty, so $C\setminus D$ is precisely the $C$-link. Since $(C,D)$ is proper, this link is non-empty. The $A$- and $B$-links lie in $A\setminus B$ and $B\setminus A$, respectively, so $|C\setminus D|\le\min\{|A\setminus B|,|B\setminus A|\}$. By \cref{matchingExists}, there are matchings between $C\setminus D$ and each of $A\setminus B$ and $B\setminus A$ that saturate $C\setminus D$. Since $N(C\setminus D)\subseteq C\cap D$, we have $|N(C\setminus D)|\le|C\cap D|<k$, which contradicts \cref{neighbourhoodLarge} applied to $(A,B)$ with $X=C\setminus D$ and the two matchings.
\end{proof}

\begin{observation}\label{countingSettingRefinement}
    Let $(A,B)$ and $(U,W)$ be separations of a graph $G$. If $(U,W)$ is $A$-dominant with respect to $(A,B)$, then the $U$- and $W$-links each have size at least $|A\cap B|+|(B\setminus A)\cap U\cap W|-|U\cap W|$.
\end{observation}

\begin{proof}
    The $A$-link is at least as large as both the $U$- and $W$-links. Thus the total size of the $B$-link, the centre and either of the $U$- and $W$-links is at most $|U\cap W|$. Since the $U$-link, $W$-link and centre partition $A\cap B$, the result follows.
\end{proof}

\begin{setting}\label{countingSideGraphSetting}
    Let $k\ge2$. Let $G$ be a $k$-block-free graph with $|G|\ge k-1$ and $\eps_k(G)>0$, chosen with the fewest vertices among all such graphs. Let $(A,B)$ be a proper separation of minimum order.

    Let $\mathcal S_A$ be the set of all proper separations $(P,Q)$ of $G$ of order below $k$ that are not $A$-dominant and such that, in the corner-diagram with $(A,B)$, the $P$-link is at most the size of the $Q$-link. Define $\mathcal S_B$ similarly. Let $L_A$ and $L_B$ be the unions of the $P$-links over the separations in $\mathcal S_A$ and $\mathcal S_B$, respectively.

    If $L_B=\varnothing$, set $X_A=Y_A=\varnothing$. Otherwise, among all separations $(U,W)\in\mathcal S_B$ with non-empty $U$-link, choose $(U_A,W_A)$ to maximise the size of the $B$-link. Let $X_A$ and $Y_A$ be subsets of the $U_A$- and $W_A$-links, respectively, each of size $\max\{|(B\setminus A)\cap U_A\cap W_A|+|A\cap B|-(k-1),0\}$.

    Define $X_B$ and $Y_B$ analogously with $A$ and $B$ interchanged, denoting the chosen separation by $(U_B,W_B)$.
\end{setting}

\begin{remark}
    By \cref{counterexampleNotConnected}, $G$ is not $(k-1)$-connected. The sets $X_A$, $Y_A$, $X_B$ and $Y_B$ can be chosen with the specified sizes by \cref{largeLink,countingSettingRefinement}. When $L_B\ne\varnothing$, a vertex of the non-empty $U_A$-link has a neighbour in $B\setminus A$ by \cref{matchingExists}. By \cref{nonDominantCorner}, this neighbour lies in the $B$-link, so the $B$-link is non-empty. Since $|A\cap B|\le k-2$ and $|U_A\cap W_A|\le k-1$, we have $|X_A|=|Y_A|\le|(B\setminus A)\cap U_A\cap W_A|-1\le k-|A\cap U_A\cap W_A|-2$. Since the $B$-link is contained in $B\setminus A$, it follows that $|X_A|=|Y_A|\le\min\{|B\setminus A|,k-|(A\cap U_A\cap W_A)\setminus L_A|-2\}$. The corresponding bounds hold with $A$ and $B$ interchanged. With any orderings of $X_A$, $Y_A$, $X_B$ and $Y_B$, the choices in \cref{countingSideGraphSetting} satisfy \cref{sideGraphSetting}.
\end{remark}

\begin{observation}\label{countingRepresentatives}
    Assume \cref{countingSideGraphSetting}. We can choose representatives $u_x\in B\setminus A$ for $x\in X_A$ and $w_y\in B\setminus A$ for $y\in Y_A$, distinct within each family, such that $xu_x\in E(G)$ for every $x\in X_A$ and $yw_y\in E(G)$ whenever $y\in Y_A\cap L_B$. Moreover, if $L_B\ne\varnothing$, then every $u_x$ necessarily lies in the $B$-link in the corner-diagram of $(A,B)$ and $(U_A,W_A)$ and we can additionally require the representatives $w_y$ with $y\notin L_B$ to lie in this link.
\end{observation}

\begin{proof}
    If $L_B=\varnothing$, then $X_A=Y_A=\varnothing$, so we are done. Using \cref{matchingExists}, choose separate matchings from $X_A$ and $Y_A\cap L_B$ into $B\setminus A$ that saturate these sets. For each $x\in X_A$, let $u_x$ be the vertex matched to $x$. For each $y\in Y_A\cap L_B$, let $w_y$ be the vertex matched to $y$.

    By \cref{nonDominantCorner}, the $BU_A$-corner is empty, so every $u_x$ lies in the $B$-link. Since $|X_A|=|Y_A|$, at least $|Y_A\setminus L_B|$ of the distinct vertices $u_x$ are not among the representatives $w_y$ for $y\in Y_A\cap L_B$. Choose distinct such vertices as $w_y$ for $y\in Y_A\setminus L_B$.
\end{proof}

\begin{construction}\label{countingSideGraphConstruction}
    Assume \cref{countingSideGraphSetting}. Choose representatives $u_x\in B\setminus A$ for $x\in X_A$ and $w_y\in B\setminus A$ for $y\in Y_A$, distinct within each family, such that $xu_x\in E(G)$ for every $x\in X_A$ and $yw_y\in E(G)$ whenever $y\in Y_A\cap L_B$. If $L_B\ne\varnothing$, then additionally require the representatives $w_y$ with $y\notin L_B$ to lie in the $B$-link in the corner-diagram of $(A,B)$ and $(U_A,W_A)$. Choose an ordering $\mathbf x_A=(x_i)$ of $X_A$ with the vertices of $X_A\cap L_A$ last. If $L_B=\varnothing$, let $\mathbf y_A=(y_j)$ be empty. Otherwise, choose an ordering $\mathbf y_A=(y_j)$ of $Y_A$ with the vertices of $Y_A\setminus L_B$ first and the vertices whose representatives lie outside the $B$-link in the corner-diagram of $(A,B)$ and $(U_A,W_A)$ last.

    Let $\mathbf u_A=(u_i)$ and $\mathbf w_A=(w_j)$, where $u_i:=u_{x_i}$ and $w_j:=w_{y_j}$. Using these orderings and representatives, apply \cref{sideGraphConstruction} to obtain $\mathcal E_A,F_A,G_A$.
\end{construction}

\begin{remark}
    By \cref{countingRepresentatives}, the representatives $u_x$ and $w_y$ can indeed be chosen.
\end{remark}

\subsection{The excess bound}\label{countingExcess}

\begin{setting}\label{countingSetting}
    Assume \cref{countingSideGraphSetting}. Apply \cref{countingSideGraphConstruction} to $(A,B)$ and $(B,A)$ to obtain $\mathbf u_A=(u_i)$, $\mathbf w_A=(w_j)$, $\mathcal E_A$, $F_A$, $G_A$ and $\mathbf u_B$, $\mathbf w_B$, $\mathcal E_B$, $F_B$, $G_B$, respectively. Let $\mathbf x_A=(x_i)$, $\mathbf y_A=(y_j)$, $\mathbf x_B$ and $\mathbf y_B$ denote the resulting orderings of $X_A$, $Y_A$, $X_B$ and $Y_B$, respectively.

    Using these choices, apply \cref{blockFreeSetting} to obtain $T$, the separation $(C,D)$, the sets $R_A$ and $R_B$, the orderings $\mathbf p_A$, $\mathbf q_A$, $\mathbf p_B$, $\mathbf q_B$ and the graphs $G_A^*$ and $G_B^*$.

    Let $\mathcal M_A$ be the set of unordered pairs of distinct non-adjacent vertices in $A\cap B$ that meet $L_A$. Define $\mathcal M_B$ analogously.
\end{setting}

\begin{remark}
    \cref{countingSetting} is a refinement of \cref{completedSideGraphSetting}. Thus every result assuming \cref{completedSideGraphSetting} also holds with \cref{countingSetting} in its place.
\end{remark}

Our goal is the excess inequality in \cref{completedSideGraphExcess}. We firstly count pairs in the half-graph patterns whose endvertices lie outside $L_A$ when constructing $G_A$ and outside $L_B$ when constructing $G_B$. \Cref{survivingPairsOneSide,survivingPairCount} give us these counts without subtracting the same non-edge twice. We then bound how many counted pairs fail the conditions that define $\mathcal E_A$ in \cref{sideGraphEdgeCount}, obtaining a lower bound for $|F_A|$. In \cref{compensationCount}, we add this bound to the change in excess caused by deleting $L_B$ from $G[B]$, then add the inequality with $A$ and $B$ interchanged. Finally, \cref{completionEdgeCount} bounds the total increase in edge counts within $T$ when forming $G_A^*$ and $G_B^*$. Every non-edge of $G[A\cap B]$ either meets $L_A\cup L_B$ or has both endvertices in $T$, so these estimates combine to prove \cref{completedSideGraphExcess}.

\begin{lemma}\label{survivingPairsOneSide}
    Assume \cref{countingSetting}. Let $Y'_A$ be the set of vertices in a final segment of $\mathbf y_A$. Let $\mathcal C_A$ consist of the pairs $x_i y_j$ such that $i+j\le|X_A|+1$, $y_j\notin Y'_A$ and $x_i,y_j\notin L_A$. Let $\mathcal P_A$ be the set of pairs between $X_A$ and $Y_A$ that meet $L_A$. Then
    \[
    \begin{aligned}
    |\mathcal C_A|
    &\ge\frac12\bigl(|X_A|^2-|Y'_A|^2\bigr)-|\mathcal P_A|\\
    &\quad+\frac12|Y_A\cap X_B|^2+\frac12|X_A\cap X_B||Y_A\cap Y_B|.
    \end{aligned}
    \]
\end{lemma}

\begin{proof}
    Let $\mathcal T_A$ be the set of pairs $x_i y_j$ where $i+j\le|X_A|+1$ and $y_j\notin Y'_A$. For each $1\le j\le|X_A|-|Y'_A|$, there are $|X_A|+1-j$ such pairs with endvertex $y_j$, so $|\mathcal T_A|=\binom{|X_A|+1}{2}-\binom{|Y'_A|+1}{2}$. Since $\mathcal C_A=\mathcal T_A\setminus\mathcal P_A$, we have
    \[
    \begin{aligned}
    |\mathcal C_A|
    &=\frac12\bigl(|X_A|^2-|Y'_A|^2\bigr)-|\mathcal P_A|\\
    &\quad+|\mathcal P_A\setminus\mathcal T_A|+\frac12\bigl(|X_A|-|Y'_A|\bigr).
    \end{aligned}
    \]

    Let $\mathcal R$ consist of the pairs $x_i y_j$ for which $y_{|X_A|+1-i},y_j\in X_B$. Let $\mathcal S$ consist of the pairs between $X_A\cap X_B$ and $Y_A\cap Y_B$. Since $X_B\subseteq L_A$, both $\mathcal R$ and $\mathcal S$ are subsets of $\mathcal P_A$. Since $X_B\cap Y_B=\varnothing$, they are disjoint. There are $|Y_A\cap X_B|$ choices for each of $i$ and $j$ in the definition of $\mathcal R$, so $|\mathcal R|=|Y_A\cap X_B|^2$. Since $\mathcal S$ consists of all pairs between $X_A\cap X_B$ and $Y_A\cap Y_B$, we have $|\mathcal S|=|X_A\cap X_B||Y_A\cap Y_B|$.

    Consider the map $x_i y_j\mapsto x_{|X_A|+1-j}y_{|X_A|+1-i}$ for pairs $x_i y_j\in(\mathcal R\cup\mathcal S)\cap\mathcal T_A$ with $i+j<|X_A|+1$. If $x_i y_j\in\mathcal R$, then $y_{|X_A|+1-i}\in X_B\subseteq L_A$, so the image belongs to $\mathcal P_A$. If $x_i y_j\in\mathcal S$, then $x_i\in X_B\subseteq L_A$ and $|X_A|+1-j>i$. Since the vertices of $X_A\cap L_A$ come last in $\mathbf x_A$, we have $x_{|X_A|+1-j}\in L_A$, so the image again belongs to $\mathcal P_A$. Its endvertices' indices add to $2|X_A|+2-i-j>|X_A|+1$, so it does not belong to $\mathcal T_A$. The image determines $i$ and $j$, so the map is injective.

    The map sends distinct pairs in $(\mathcal R\cup\mathcal S)\cap\mathcal T_A$ with $i+j<|X_A|+1$ to distinct elements of $\mathcal P_A\setminus\mathcal T_A$, so there are at most $|\mathcal P_A\setminus\mathcal T_A|$ such pairs. There are $|X_A|-|Y'_A|$ pairs in $\mathcal T_A$ satisfying $i+j=|X_A|+1$, one for each $1\le j\le|X_A|-|Y'_A|$. Also, at most $|\mathcal P_A\setminus\mathcal T_A|$ pairs in $\mathcal R\cup\mathcal S$ lie outside $\mathcal T_A$. Therefore
    \[
    \begin{aligned}
    |\mathcal P_A\setminus\mathcal T_A|+\frac12\bigl(|X_A|-|Y'_A|\bigr)
    &\ge\frac12\bigl(|\mathcal R|+|\mathcal S|\bigr)\\
    &=\frac12|Y_A\cap X_B|^2+\frac12|X_A\cap X_B||Y_A\cap Y_B|.
    \end{aligned}
    \]
    Substituting this bound into the identity for $|\mathcal C_A|$ proves the result.
\end{proof}

\begin{lemma}\label{survivingPairCount}
    Assume \cref{countingSetting}. Let $Y'_A$ and $Y'_B$ be the sets of vertices in final segments of $\mathbf y_A$ and $\mathbf y_B$, respectively. Let $\mathcal C_A$ consist of the pairs $x_i y_j$ such that $i+j\le|X_A|+1$, $y_j\notin Y'_A$ and $x_i,y_j\notin L_A$. Define $\mathcal C_B$ analogously with $A$ and $B$ interchanged. Then
    \[
    |\mathcal C_A|+|\mathcal C_B|+|\mathcal M_A\cap\mathcal M_B|
    \ge\frac12\bigl(|X_A|^2-|Y'_A|^2+|X_B|^2-|Y'_B|^2\bigr).
    \]
\end{lemma}

\begin{proof}
    Let $\mathcal P_A$ be the set of pairs between $X_A$ and $Y_A$ that meet $L_A$. Define $\mathcal P_B$ analogously with $A$ and $B$ interchanged. Since $X_A\subseteq L_B$ and $X_B\subseteq L_A$, every pair in $\mathcal P_A\cup\mathcal P_B$ meets both $L_A$ and $L_B$. Each pair in $\mathcal P_A$ joins the $U_A$- and $W_A$-links and is therefore a non-edge of $G$. The same holds for $\mathcal P_B$, so $\mathcal P_A\cup\mathcal P_B\subseteq\mathcal M_A\cap\mathcal M_B$.

    The pairs in $\mathcal P_A\cap\mathcal P_B$ are precisely those between $X_A\cap X_B$ and $Y_A\cap Y_B$, together with those between $X_A\cap Y_B$ and $Y_A\cap X_B$. Thus
    \[
    |\mathcal P_A\cap\mathcal P_B|
    =|X_A\cap X_B||Y_A\cap Y_B|+|X_A\cap Y_B||Y_A\cap X_B|.
    \]
    Adding the bound in \cref{survivingPairsOneSide} to the bound obtained with $A$ and $B$ interchanged, we obtain
    \[
    \begin{aligned}
    |\mathcal C_A|+|\mathcal C_B|
    &\ge\frac12\bigl(|X_A|^2-|Y'_A|^2+|X_B|^2-|Y'_B|^2\bigr)-|\mathcal P_A|-|\mathcal P_B|\\
    &\quad+|X_A\cap X_B||Y_A\cap Y_B|+\frac12\bigl(|Y_A\cap X_B|^2+|X_A\cap Y_B|^2\bigr)\\
    &\ge\frac12\bigl(|X_A|^2-|Y'_A|^2+|X_B|^2-|Y'_B|^2\bigr)-|\mathcal P_A|-|\mathcal P_B|\\
    &\quad+|X_A\cap X_B||Y_A\cap Y_B|+|X_A\cap Y_B||Y_A\cap X_B|\\
    &=\frac12\bigl(|X_A|^2-|Y'_A|^2+|X_B|^2-|Y'_B|^2\bigr)-|\mathcal P_A\cup\mathcal P_B|\\
    &\ge\frac12\bigl(|X_A|^2-|Y'_A|^2+|X_B|^2-|Y'_B|^2\bigr)-|\mathcal M_A\cap\mathcal M_B|,
    \end{aligned}
    \]
    as required.
\end{proof}

\begin{lemma}\label{sideGraphEdgeCount}
    Assume \cref{countingSetting}. Let $Y'_A$ consist of the final $\min\{|Y_A\cap L_B|,|B|-k+1-|X_A|\}$ vertices of $\mathbf y_A$. Let $\mathcal C_A$ consist of the pairs $x_i y_j$ such that $i+j\le|X_A|+1$, $y_j\notin Y'_A$ and $x_i,y_j\notin L_A$. Then
    \[
    \begin{aligned}
    |F_A|
    &\ge|\mathcal C_A|-(k-1-|A\cap B|+|X_A|)|L_B|\\
    &\quad+e_G(L_B,B\setminus A)-|Y'_A|\,|L_B\setminus(X_A\cup Y'_A)|.
    \end{aligned}
    \]
\end{lemma}

\begin{proof}
    By \cref{minimumDegree}, a vertex in the non-empty set $B\setminus A$ has at least $k-1$ neighbours, all of which lie in $B$, so $|B|\ge k$. If $X_A\ne\varnothing$, then $|X_A|+k-1=|A\cap B|+|(B\setminus A)\cap U_A\cap W_A|$. In this case, $|B|-k+1-|X_A|$ is the number of vertices of $B\setminus A$ outside the $B$-link in the corner-diagram of $(A,B)$ and $(U_A,W_A)$. If $X_A=\varnothing$, then $|B|-k+1-|X_A|\ge0$ since $|B|\ge k$. Thus the size specified for $Y'_A$ is non-negative.

    Since the vertices of $Y_A\setminus L_B$ come first in $\mathbf y_A$ and $|Y'_A|\le|Y_A\cap L_B|$, we have $Y'_A\subseteq Y_A\cap L_B$. When $L_B\ne\varnothing$, a representative $w_j$ lies outside the chosen $B$-link only if $y_j\in Y_A\cap L_B$. There are at most $|B|-k+1-|X_A|$ such representatives and the vertices with these representatives come last in $\mathbf y_A$. Thus $w_j$ lies in the $B$-link whenever $y_j\notin Y'_A$.

    For each $v\in L_B$, there is some $(P,Q)\in\mathcal S_B$ whose $P$-link contains $v$. By \cref{nonDominantCorner}, every neighbour of $v$ outside $A$ lies in the $B$-link in the corner-diagram of $(A,B)$ and $(P,Q)$. By the choice of $(U_A,W_A)$, this link has size at most $|(B\setminus A)\cap U_A\cap W_A|$. Since $|X_A|\ge|(B\setminus A)\cap U_A\cap W_A|+|A\cap B|-(k-1)$, we have $|N(v)\setminus A|\le k-1-|A\cap B|+|X_A|$.

    Every pair in $\mathcal C_A\cap\mathcal E_A$ belongs to $F_A$, so we bound the number of pairs in $\mathcal C_A\setminus\mathcal E_A$. Such a pair satisfies $x_iw_j\notin E(G)$ or both $y_j\in L_B$ and $y_ju_i\notin E(G)$.

    For each $x_i\in X_A$, all its neighbours outside $A$ lie in the $B$-link $(B\setminus A)\cap U_A\cap W_A$. The representatives $w_j$ with $y_j\notin Y'_A$ are distinct vertices of this link. Thus there are at most $k-1-|A\cap B|+|X_A|-|N(x_i)\setminus A|$ pairs $x_i y_j\in\mathcal C_A$ with $x_iw_j\notin E(G)$.

    For $y_j\in(Y_A\setminus Y'_A)\cap L_B$, we have $|Y'_A|<|Y_A\cap L_B|$. Thus the minimum defining $|Y'_A|$ equals $|B|-k+1-|X_A|$, so $|Y'_A|=|B|-k+1-|X_A|=|(B\setminus A)\setminus(U_A\cap W_A)|$. Therefore $y_j$ has at most $|Y'_A|$ neighbours in $(B\setminus A)\setminus(U_A\cap W_A)$ and hence at least $|N(y_j)\setminus A|-|Y'_A|$ neighbours in the chosen $B$-link. Since the vertices $u_i$ are distinct and lie in the $B$-link, there are at most $k-1-|A\cap B|+|X_A|-|N(y_j)\setminus A|+|Y'_A|$ pairs $x_i y_j\in\mathcal C_A$ with $y_ju_i\notin E(G)$.

    We sum the bounds for the number of pairs with $x_iw_j\notin E(G)$ over $x_i\in X_A$ and the bounds for the number of pairs with $y_ju_i\notin E(G)$ over $y_j\in(Y_A\setminus Y'_A)\cap L_B$. The sets $X_A$ and $(Y_A\setminus Y'_A)\cap L_B$ are disjoint subsets of $L_B$, and $(Y_A\setminus Y'_A)\cap L_B$ has at most $|L_B\setminus(X_A\cup Y'_A)|$ vertices. Since $k-1-|A\cap B|+|X_A|-|N(v)\setminus A|\ge0$ for every $v\in L_B$ and $\sum_{v\in L_B}|N(v)\setminus A|=e_G(L_B,B\setminus A)$, we obtain
    \[
    \begin{aligned}
    |F_A|
    &\ge|\mathcal C_A|-|\mathcal C_A\setminus\mathcal E_A|\\
    &\ge|\mathcal C_A|-(k-1-|A\cap B|+|X_A|)|L_B|\\
    &\quad+e_G(L_B,B\setminus A)-|Y'_A|\,|L_B\setminus(X_A\cup Y'_A)|,
    \end{aligned}
    \]
    as required.
\end{proof}

\begin{lemma}\label{compensationCount}
    Assume \cref{countingSetting}. Then
    \[
    \begin{aligned}
    \eps_k(G_A)+\eps_k(G_B)
    &\ge\eps_k(G[A])+\eps_k(G[B])+|\mathcal M_A\cup\mathcal M_B|\\
    &\quad+\frac12\max\{k-1-|G_A|,0\}^2
    +\frac12\max\{k-1-|G_B|,0\}^2.
    \end{aligned}
    \]
\end{lemma}

\begin{proof}
    Deleting $L_B$ from $G[B]$ removes $e_G(L_B,B\setminus A)$ edges outside $A\cap B$ and $\binom{|A\cap B|}{2}-\binom{|A\cap B|-|L_B|}{2}-|\mathcal M_B|$ edges within $A\cap B$, so
    \[
    \begin{aligned}
    \eps_k(G[B\setminus L_B])-\eps_k(G[B])
    &=|\mathcal M_B|-e_G(L_B,B\setminus A)\\
    &\quad+(k-1-|A\cap B|)|L_B|+\frac12|L_B|^2.
    \end{aligned}
    \]

    Let $Y'_A$ consist of the final $\min\{|Y_A\cap L_B|,|B|-k+1-|X_A|\}$ vertices of $\mathbf y_A$. Let $\mathcal C_A$ consist of the pairs $x_i y_j$ such that $i+j\le|X_A|+1$, $y_j\notin Y'_A$ and $x_i,y_j\notin L_A$. Let $r_A:=|L_B\setminus(X_A\cup Y'_A)|$. Define $Y'_B$, $\mathcal C_B$ and $r_B$ analogously with $A$ and $B$ interchanged.

    Adding the lower bound for $|F_A|$ from \cref{sideGraphEdgeCount} to the identity above cancels the terms involving $e_G(L_B,B\setminus A)$. Since the vertices of $Y_A\setminus L_B$ come first in $\mathbf y_A$, we have $Y'_A\subseteq Y_A\cap L_B$. Thus $X_A$ and $Y'_A$ are disjoint subsets of $L_B$, so $|L_B|=|X_A|+|Y'_A|+r_A$. Substituting this expression, we obtain
    \[
    \begin{aligned}
    \eps_k(G[B\setminus L_B])+|F_A|
    &\ge\eps_k(G[B])+|\mathcal M_B|+\frac12r_A^2\\
    &\quad+|\mathcal C_A|-\frac12\bigl(|X_A|^2-|Y'_A|^2\bigr).
    \end{aligned}
    \]

    Since every pair in $F_A$ is a non-edge of $G$, we have $\eps_k(G_A)=\eps_k(G[A\setminus L_A])+|F_A|$. Similarly, $\eps_k(G_B)=\eps_k(G[B\setminus L_B])+|F_B|$. Apply the preceding inequality with $A$ and $B$ interchanged and add the two inequalities. By \cref{survivingPairCount} and $|\mathcal M_A|+|\mathcal M_B|-|\mathcal M_A\cap\mathcal M_B|=|\mathcal M_A\cup\mathcal M_B|$, we obtain
    \[
    \begin{aligned}
    \eps_k(G_A)+\eps_k(G_B)
    &\ge\eps_k(G[A])+\eps_k(G[B])+|\mathcal M_A\cup\mathcal M_B|\\
    &\quad+\frac12r_A^2+\frac12r_B^2.
    \end{aligned}
    \]
    Finally, $r_A=|L_B|-|X_A|-|Y'_A|\ge k-1-|B|+|L_B|=k-1-|G_B|$ since $|Y'_A|\le|B|-k+1-|X_A|$. Since $r_A\ge0$, we have $r_A\ge\max\{k-1-|G_B|,0\}$. Similarly, $r_B\ge\max\{k-1-|G_A|,0\}$, which proves the result.
\end{proof}

\begin{lemma}\label{completionEdgeCount}
    Assume \cref{countingSetting}. Then $e(G_A^*)-e(G_A)+e(G_B^*)-e(G_B)\ge\binom{|T|}{2}-e(G[T])$.
\end{lemma}

\begin{proof}
    No edge in $F_A\cup F_B$ has both endvertices in $T$, so $G_A[T]=G_B[T]=G[T]$. Every non-edge of $G[T]$ that is not between $T\setminus D$ and $T\setminus C$ has both endvertices in $T\cap C$ or $T\cap D$. Since both sets are completed to cliques in both graphs, each such pair contributes two to $e(G_A^*)-e(G_A)+e(G_B^*)-e(G_B)$.

    Since $(C,D)$ is a separation of $G$, every pair between $T\setminus D$ and $T\setminus C$ is a non-edge of $G[T]$. It therefore suffices to show that the sum of the numbers of edges between these sets in $G_A^*$ and $G_B^*$ is at least $|T\setminus D||T\setminus C|$.

    The sets $T\setminus D$, $T\setminus C$, $R_A$ and $R_B$ lie in $(A\cap B)\cup(C\cap D)$. The sets $T\setminus D$ and $T\setminus C$ are disjoint from each other and from $R_A\cup R_B$. We also have $R_A\cap R_B=T\cap C\cap D\subseteq A\cap B\cap C\cap D$. Every vertex counted twice in the sum of the sizes of these four sets lies in $A\cap B\cap C\cap D$ and is therefore also counted twice in $|A\cap B|+|C\cap D|$. Since $|A\cap B|\le k-2$ and $|C\cap D|\le k-1$, we obtain
    \[
        |T\setminus D|+|T\setminus C|+|R_A|+|R_B|
        \le|A\cap B|+|C\cap D|\le2k-3.
    \]

    For each pair of indices $1\le i\le|T\setminus D|$ and $1\le j\le|T\setminus C|$, we count an edge in one of $G_A^*$ and $G_B^*$ as follows. If $i+j\le k-1-|R_A|$, count the edge of $G_A^*$ whose endvertices have positions $i$ and $j$ in $\mathbf p_A$ and $\mathbf q_A$, respectively. Otherwise, $i+j\ge k-|R_A|$. Combining this with $|T\setminus D|+|T\setminus C|+|R_A|+|R_B|\le2k-3$, we obtain $(|T\setminus D|+1-i)+(|T\setminus C|+1-j)\le k-1-|R_B|$. In this case, count the edge of $G_B^*$ whose endvertices have positions $|T\setminus D|+1-i$ and $|T\setminus C|+1-j$ in $\mathbf p_B$ and $\mathbf q_B$, respectively. These edges exist by \cref{blockFreeSetting}.

    Distinct index pairs counted in the same graph determine distinct edges. We have therefore counted $|T\setminus D||T\setminus C|$ edges between these sets across the two graphs. Each contributes one to $e(G_A^*)-e(G_A)+e(G_B^*)-e(G_B)$. Counting also the contributions from the non-edges of $G[T]$ that do not join these sets, we obtain
    \[
        e(G_A^*)-e(G_A)+e(G_B^*)-e(G_B)
        \ge\binom{|T|}{2}-e(G[T]),
    \]
    as required.
\end{proof}

\begin{lemma}\label{completedSideGraphExcess}
    Assume \cref{countingSetting}. Then
    \[
    \begin{aligned}
    \eps_k(G_A^*)+\eps_k(G_B^*)
    &\ge\eps_k(G)+\frac12(k-1-|A\cap B|)^2\\
    &\quad+\frac12\max\{k-1-|G_A^*|,0\}^2
    +\frac12\max\{k-1-|G_B^*|,0\}^2.
    \end{aligned}
    \]
\end{lemma}

\begin{proof}
    Every non-edge of $G[A\cap B]$ either meets $L_A\cup L_B$ or has both endvertices in $T$, so
    \[
    |\mathcal M_A\cup\mathcal M_B|+\binom{|T|}{2}-e(G[T])
    =\binom{|A\cap B|}{2}-e(G[A\cap B]).
    \]
        Since $|G_A^*|=|G_A|$, we have $\eps_k(G_A^*)-\eps_k(G_A)=e(G_A^*)-e(G_A)$. The analogous identity holds for $G_B^*$ and $G_B$. By \cref{completionEdgeCount}, we therefore have
    \[
        \eps_k(G_A^*)+\eps_k(G_B^*)
        \ge\eps_k(G_A)+\eps_k(G_B)+\binom{|T|}{2}-e(G[T]).
    \]
    By applying \cref{compensationCount} to $\eps_k(G_A)+\eps_k(G_B)$ and substituting $|\mathcal M_A\cup\mathcal M_B|+\binom{|T|}{2}-e(G[T])=\binom{|A\cap B|}{2}-e(G[A\cap B])$, we obtain
    \[
    \begin{aligned}
    \eps_k(G_A^*)+\eps_k(G_B^*)
    &-\frac12\max\{k-1-|G_A^*|,0\}^2
    -\frac12\max\{k-1-|G_B^*|,0\}^2\\
    &\ge\eps_k(G[A])+\eps_k(G[B])+\binom{|A\cap B|}{2}-e(G[A\cap B]).
    \end{aligned}
    \]

    Since $(A,B)$ is a separation of $G$, every edge of $G$ belongs to $G[A]$ or $G[B]$. The edges belonging to both are precisely those in $G[A\cap B]$, so $e(G[A])+e(G[B])=e(G)+e(G[A\cap B])$. We also have $|A|+|B|=|G|+|A\cap B|$. By substituting these equalities into the definition of excess, we obtain
    \[
        \eps_k(G[A])+\eps_k(G[B])
        =\eps_k(G)+\eps_k(G[A\cap B]).
    \]

    Completing $G[A\cap B]$ to a clique adds $\binom{|A\cap B|}{2}-e(G[A\cap B])$ edges and changes no vertices. It follows that
    \[
        \eps_k(G[A\cap B])+\binom{|A\cap B|}{2}-e(G[A\cap B])
        =\eps_k(K_{|A\cap B|}).
    \]
    By \cref{cliqueExcess}, we have $\eps_k(K_{|A\cap B|})=\frac12(k-1-|A\cap B|)^2$. Substituting these identities into the lower bound on $\eps_k(G_A^*)+\eps_k(G_B^*)$ proves the result.
\end{proof}

\begin{proof}[Proof of \cref{mainTheorem}]
    Suppose there is a $k$-block-free graph $G$ such that $|G|\ge k-1$ and $\eps_k(G)>0$. Choose $G$ with the fewest vertices among all such graphs. By \cref{counterexampleNotConnected}, there is a proper separation $(A,B)$ of minimum order with $|A\cap B|\le k-2$. Choose the sets and separations in \cref{countingSideGraphSetting}. Apply \cref{countingSideGraphConstruction} to $(A,B)$ and $(B,A)$ to obtain $G_A$ and $G_B$, respectively. Using these choices, apply \cref{blockFreeSetting} to obtain $G_A^*$ and $G_B^*$. The resulting graphs and choices satisfy \cref{countingSetting}.
    
    By \cref{completionFree}, the graphs $G_A^*$ and $G_B^*$ are $k$-block-free. Their vertex sets are $A\setminus L_A$ and $B\setminus L_B$, respectively, so they both have fewer vertices than $G$. For $H\in \{G_A^*,G_B^*\}$, it follows from the minimality of $G$ that $\eps_k(H)\le0$ if $|H|\ge k-1$. If $|H|<k-1$, then $e(H)\le\binom{|H|}{2}$, so $\eps_k(H)\le\eps_k(K_{|H|})=\frac12(k-1-|H|)^2$ by \cref{cliqueExcess}. Thus $\eps_k(H)\le\frac12\max\{k-1-|H|,0\}^2$ in either case. By \cref{completedSideGraphExcess}, we therefore have
    \[
    \begin{aligned}
    0
    &\ge\eps_k(G_A^*)+\eps_k(G_B^*)\\
    &\quad-\frac12\max\{k-1-|G_A^*|,0\}^2
    -\frac12\max\{k-1-|G_B^*|,0\}^2\\
    &\ge\eps_k(G)+\frac12(k-1-|A\cap B|)^2>0,
    \end{aligned}
    \]
    which is a contradiction.
\end{proof}

\section{Concluding remarks}

For $k\ge3$, let $\delta_k$ be the least integer $d$ such that every non-empty graph of minimum degree at least $d$ contains a $k$-block, as in \cite[Problem~2]{CDHH}. Since the average degree is at least the minimum degree, \cref{mainTheorem} implies $\delta_k\le2k-3$, which improves the upper bound of $2k-2$ from \cite[Theorem~4.2]{CDHH}. For $k=3$, this bound coincides with the lower bound in \cite[Example~6]{CDHH} and so $\delta_3=3$. For $(k-1)$-connected graphs, minimum degree at least $\lfloor3(k-1)/2\rfloor$ guarantees a $k$-block~\cite[Theorem~4.6]{CDHH}; our result does not settle whether this minimum-degree condition suffices in general.

\begin{problem}\label{minimumDegreeProblem}
    Determine $\delta_k$ for $k\ge4$.
\end{problem}

Carmesin, Diestel, Hamann and Hundertmark also ask the following~\cite[Problem~1]{CDHH}.

\begin{problem}\label{connectedInseparableProblem}
    Let $k\ge3$. Does every minimum- or average-degree bound that forces a $k$-block also force a $(<k)$-inseparable set of at least $k$ vertices inducing a connected subgraph?
\end{problem}

Our proof does not establish this stronger conclusion for the average-degree bound $2k-3$.

\begin{acknowledgment}
    I am grateful to Johannes Carmesin for introducing me to $k$-blocks, suggesting that I work on this problem and discussing it with me. I am also grateful to Lilly-Marie Lorenz for many discussions on the cases for small values of $k$, which were instrumental in developing the proof strategy.
\end{acknowledgment}

\begin{aidisclosure}
    ChatGPT was used to assist with developing, simplifying, checking and writing the proofs of the counting arguments in \cref{countingExcess}. In the early stages of the project, it was also used to write code for testing conjectures in small cases. Other uses included discussing the organisation of the paper, suggesting improvements to presentation and phrasing, checking spelling and grammar and generating the TikZ code for the figures. Except for the assistance described above and material attributed to other sources, the work is my own. I take responsibility for the mathematical arguments and the final text.
\end{aidisclosure}

\end{document}